\documentclass[12pt,letterpaper,reqno]{amsart}

\usepackage[T1]{fontenc}
\usepackage[utf8]{inputenc}
\usepackage{mathptmx}
\usepackage{microtype}

\usepackage{amsmath,amssymb,amsfonts,mathtools}
\usepackage{mathrsfs}

\usepackage{booktabs}
\usepackage{enumitem}
\usepackage{xcolor}
\usepackage[
colorlinks=true,
linkcolor=red,
citecolor=blue,
urlcolor=blue,
pdfencoding=auto,
psdextra
]{hyperref}

\usepackage[noabbrev,capitalise]{cleveref}
\usepackage{comment}

\theoremstyle{plain}
\newtheorem{theorem}{Theorem}[section]
\newtheorem{lemma}[theorem]{Lemma}
\newtheorem{proposition}[theorem]{Proposition}
\newtheorem{corollary}[theorem]{Corollary}

\theoremstyle{definition}
\newtheorem{definition}[theorem]{Definition}
\newtheorem{example}[theorem]{Example}

\theoremstyle{remark}
\newtheorem{remark}[theorem]{Remark}

\newcommand{\N}{\mathbb N}
\newcommand{\R}{\mathbb R}
\newcommand{\Z}{\mathbb Z}
\newcommand{\Fcal}{\mathcal F}
\newcommand{\Mcal}{\mathcal M}
\newcommand{\Bcal}{\mathcal B}
\newcommand{\Ucal}{\mathcal U}
\newcommand{\eps}{\varepsilon}
\newcommand{\ba}{\mathbf a}
\newcommand{\bw}{\mathbf w}
\newcommand{\btheta}{\boldsymbol{\theta}}
\usepackage{bm}
\renewcommand{\btheta}{\bm{\theta}}
\newcommand{\push}{*}
\newcommand{\htop}{h_{\mathrm{top}}}
\newcommand{\id}{\operatorname{id}}
\DeclareMathOperator{\diam}{diam}

\DeclareMathOperator{\supp}{supp}
\newcommand{\hFH}{h_{\mathrm{FH}}}
\newcommand{\hB}{h_{\mathrm{top}}^{B}}
\numberwithin{equation}{section}
\setlist[enumerate,1]{label=\textup{(\roman*)},leftmargin=*,itemsep=2pt}
\setlist[itemize]{leftmargin=*,itemsep=2pt}

\title[Weighted Entropy of Induced Systems]
{Weighted Entropy and Pressure of Induced Amenable Group Actions}

\author[X. Wang]{Xiaochen Wang}
\address{School of Mathematical Sciences, University of Science and Technology of China, Hefei, 230026, Anhui, People’s Republic of China}
\email{xcwang97@ustc.edu.cn}

\date{}

\hypersetup{
  pdftitle={Weighted Entropy and Pressure of Induced Amenable Group Actions},
  pdfauthor={Xiaochen Wang},
  pdfsubject={Topological dynamics and thermodynamic formalism},
  pdfkeywords={amenable group action, weighted entropy, weighted pressure,
  induced system, empirical measures, relative entropy}
}

\begin{document}

\begin{abstract}
Let $G$ be a countably infinite discrete amenable group, and let
$\mathbf X$ be a finite factor tower of compact metrizable $G$-systems. For nonnegative weights with a positive first weight, we determine the minimum and maximum weighted measure-theoretic entropies at a prescribed barycenter on empirical measure towers with a fixed
sample size, and we obtain exact pressure formulas for barycentric potentials. 
We establish the zero--infinity dichotomy for the weighted topological entropy of the induced tower and classify its weighted pressure.
For $\Z$-actions with a single factor map, we prove that the zero--infinity dichotomy of covering weighted entropy of subsets is preserved.  
For the Feng--Huang weighted entropy of subsets on finite towers,
we illustrate that zero weighted entropy result no longer holds.

\end{abstract}

\maketitle

\pagestyle{headings}
\markboth{}{}

\section{Introduction}
\label{sec:introduction}
Weighted entropy characterizes the dynamical complexity at successive levels of a factor tower. 
It was motivated by the dimension theory of nonconformal invariant sets, especially self-affine carpets and sponges. For diagonal expanding maps, different expansion rates along the coordinate directions lead to dimension formulas involving weighted sums of measure-theoretic entropies \cite{BarralFeng2012,FengHuang2016,Tsukamoto2023}.
In the symbolic setting, Barral and Feng developed a weighted thermodynamic formalism for factor maps between subshifts over finite alphabets \cite{BarralFeng2012}. Subsequently, using weighted Bowen balls and a Carath\'eodory construction, Feng and Huang defined weighted topological entropy and pressure for finite factor towers of compact metrizable dynamical systems and established the corresponding variational principles \cite{FengHuang2016}. 
Tsukamoto introduced an alternative covering definition for a single factor map \cite{Tsukamoto2023}, and
Alibabaei extended this definition recursively to finite factor towers and proved the associated variational principle \cite{Alibabaei2025}. 
For actions of countably infinite discrete amenable groups, Yang, Chen, Yang and Yang established a variational principle for weighted topological pressure associated with a single factor map \cite{YangEtAl2023}. Later, Yin and Xiao developed the recursive definition for arbitrary finite factor towers and proved its variational principle \cite{YinXiao2024}. Their recursive definition and variational principle provide the framework for our full-space results.
For a single factor map, Tsukamoto proved that the Feng--Huang weighted entropy of any subset is bounded above by its covering weighted entropy, and this inequality can be strict even for compact subsets \cite[Theorem~1.1 and Proposition~4.2]{Tsukamoto2026Comparison}.

Another line of research concerns the relation between a dynamical system and its induced action on the space of probability measures. 
If a discrete group $G$ acts continuously on a compact metrizable space $X$, then the push-forward maps induce a continuous action on $\Mcal(X)$, the space of Borel probability measures on $X$ endowed with the weak$^{*}$ topology. 
For a single transformation, Bauer and Sigmund systematically investigated which dynamical properties pass from the original system to the induced system \cite{BauerSigmund1975}. 
In particular, they showed that positive topological entropy of the original system implies infinite topological entropy of the induced system \cite{BauerSigmund1975}. 
On the other hand, Glasner and Weiss proved that zero topological entropy is preserved \cite{GlasnerWeiss1995}. 
Both conclusions remain valid for actions of countably infinite discrete amenable groups; see \cite{ShiZhang2025}. 
For a nonempty compact subset, Huo and Wang proved the zero--infinity dichotomy for the ordinary upper capacity entropy of the space of probability measures supported on it \cite{HuoWang2026}.
Moreover, for Bowen entropy, they showed that positive Bowen entropy implies infinite Bowen entropy of the corresponding space of supported probability measures, and they also constructed a compact noninvariant subset with zero Bowen entropy whose space of supported probability measures has infinite Bowen entropy \cite{HuoWang2026}.
In addition, invariant measures on a space of probability measures with a prescribed barycenter also arise in the study of quasifactors. 
Glasner and Weiss examined their relation to self-joinings and entropy \cite{GlasnerWeiss2003}. 

Further developments on induced systems include uniformly positive entropy \cite{BernardesDarjiVermersch2022} and relative uniformly positive entropy for amenable group actions \cite{LiuWei2024}. 
In a related direction, Burguet and Shi proved that positive topological entropy of the original system implies infinite mean topological dimension of the induced system \cite{BurguetShi2025}, which was later extended by Shi and Zhang to actions of countably infinite discrete amenable groups \cite{ShiZhang2025}.
More recently, Liu and Qiao studied the relative
topological entropy and relative mean dimension of induced factor maps for amenable group actions \cite{LiuQiao2025}. 

In this paper, we study the weighted entropy and pressure of finite empirical measure towers and of the full induced tower.
We are mainly interested in three quantitative questions: how the complexity depends on the sample size,
which entropy values can occur at a fixed barycenter, and how the contributions of successive factor extensions change when the sample points share a prescribed common factor coordinate. 
By using finite symmetric quotients and relatively independent self-joinings, we determine the corresponding entropy extrema and pressure formulas.
In the discrete-time setting, we also compare the entropy of a subset with the entropies of its empirical measure spaces and of the space of probability measures supported on it. 
On a finite factor tower, it follows from the corresponding variational principles \cite{FengHuang2016,Tsukamoto2023,Alibabaei2025} that the covering and Feng--Huang definitions coincide on the full space after appropriate normalization.
However, for subsets, the choice of definition affects both comparisons.
Therefore, we examine these two definitions separately.


We now introduce the notation and state our main results.
Let $G$ be a countably infinite discrete amenable group, and let
\begin{equation}
    (X_1,G)\xrightarrow{\pi_1}(X_2,G)
    \xrightarrow{\pi_2}\cdots
    \xrightarrow{\pi_{k-1}}(X_k,G),
    \qquad k\geq 2,
    \label{eq:intro-tower}
\end{equation}
be a finite factor tower of compact metrizable $G$-systems.
We denote this tower by $\mathbf X$ and write
\begin{align*}
    \tau_0=\id_{X_1},
    \qquad
    \tau_{i-1}=\pi_{i-1}\circ\cdots\circ\pi_1:
    X_1\longrightarrow X_i
    \quad (2\leq i\leq k).
\end{align*}
Fix a weight vector
\begin{equation}
    \ba=(a_1,\ldots,a_k),
    \qquad a_1>0,
    \qquad a_i\geq 0
    \quad (2\leq i\leq k).
    \label{eq:intro-weights}
\end{equation}
Let $\Mcal_G(X_1)$ denote the set of $G$-invariant Borel probability
measures on $X_1$. For $\mu\in\Mcal_G(X_1)$, define
\begin{equation}
    \mu_i=(\tau_{i-1})_{\push}\mu
    \quad (1\leq i\leq k),
    \qquad
    h_\mu^{\ba}(G,\mathbf X)
    =\sum_{i=1}^k a_i h_{\mu_i}(G,X_i).
    \label{eq:intro-weighted-measure-entropy}
\end{equation}
We use the convention $0\cdot(+\infty)=0$.
With the recursive definition parameterized and normalized by the entropy weights $\ba$, it follows from the weighted variational principle
\cite{YinXiao2024} that
$$
h_{\mathrm{top}}^{\ba}(G,\mathbf X)
=
\sup_{\mu\in\Mcal_G(X_1)}
h_\mu^{\ba}(G,\mathbf X).
$$

For each $1\leq i<k$, the push-forward map
$\widehat\pi_i=(\pi_i)_{\push}$ is a factor map from
$(\Mcal(X_i),G)$ to $(\Mcal(X_{i+1}),G)$.
These maps form the induced factor tower
\begin{equation}
    (\Mcal(X_1),G)
    \xrightarrow{\widehat\pi_1}(\Mcal(X_2),G)
    \xrightarrow{\widehat\pi_2}\cdots
    \xrightarrow{\widehat\pi_{k-1}}(\Mcal(X_k),G).
    \label{eq:intro-induced-tower}
\end{equation}
We denote this {\it induced tower} by $\Mcal\mathbf X$ and write
$\widehat\tau_{i-1}=(\tau_{i-1})_{\push}$, including
$\widehat\tau_0=\id_{\Mcal(X_1)}$. 

For an integer $m\geq1$, define
\[
e_{i,m}(x_1,\ldots,x_m)=\frac1m\sum_{r=1}^m\delta_{x_r},
\qquad E_m(X_i)=e_{i,m}(X_i^m).
\]
The restricted induced factor maps form a compact invariant tower, which we denote by $\mathbf E_m$ and call an {\it empirical tower}, where repeated sample points are allowed. 
For $\Lambda\in\Mcal(\Mcal(X_1))$, its {\it barycenter} $b(\Lambda)$ is determined by
\[
\int_{X_1}\psi\,db(\Lambda)
=\int_{\Mcal(X_1)}\int_{X_1}\psi\,d\eta\,d\Lambda(\eta),
\qquad \psi\in C(X_1).
\]
For $1\leq i\leq k$ and $x\in X_i$, we write $\Delta_i(x)=\delta_x$. For $\varphi\in C(X_1)$, define the {\it barycentric potential}
\begin{align*}
\widehat\varphi(\eta)=\int_{X_1}\varphi\,d\eta,
\qquad \eta\in\Mcal(X_1).
\end{align*}
We use the normalization of weighted pressure for which
\[
P^{\ba}(G,\mathbf X,\varphi)
=\sup_{\mu\in\Mcal_G(X_1)}
\left\{h_\mu^{\ba}(G,\mathbf X)+\int_{X_1}\varphi\,d\mu\right\},
\]
so that the coefficient of the potential function integral in the weighted variational formula is $1$.
We use the same normalization on every induced or empirical tower.

Our first result determines the range of weighted entropy of the induced tower at a fixed barycenter
and gives exact formulas for the weighted entropy and pressure of the empirical tower.

\begin{theorem}
\label{thm:intro-empirical}
Let $m\geq1$ and $\mu\in\Mcal_G(X_1)$, and set
\[
\mathscr Q_m(\mu)=
\{\Lambda\in\Mcal_G(E_m(X_1)):b(\Lambda)=\mu\}.
\]
Then every $\Lambda\in\mathscr Q_m(\mu)$ satisfies
\[
h_\mu^{\ba}(G,\mathbf X)
\leq h_\Lambda^{\ba}(G,\Mcal\mathbf X)
\leq m h_\mu^{\ba}(G,\mathbf X).
\]
The lower and upper bounds are attained by $(\Delta_1)_{\push}\mu$
and $(e_{1,m})_{\push}(\mu^{\otimes m})$, respectively. If
$h_\mu^{\ba}(G,\mathbf X)<\infty$, every value between these bounds
is attained. Moreover, for every $\varphi\in C(X_1)$,
\begin{align*}
P^{\ba}(G,\mathbf E_m,\widehat\varphi)
&=mP^{\ba}(G,\mathbf X,\varphi/m),\\
\htop^{\ba}(G,\mathbf E_m)
&=m\htop^{\ba}(G,\mathbf X).
\end{align*}
\end{theorem}

Using relative independence, we can carry out a more refined construction.
Fix $2\leq j\leq k$, and set
\[
E_m^{(j)}(X_1)=
\{\eta\in E_m(X_1):
\widehat\tau_{j-1}\eta\in\Delta_j(X_j)\}.
\]
Its images under the induced factor maps form a compact invariant tower $\mathbf E_m^{(j)}$, in which all sample points share the same coordinate in $X_j$. For $\mu\in\Mcal_G(X_1)$, let
\begin{equation}
D_j^{\ba}(\mu)=\sum_{i<j}a_i h_{\mu_i}(G,X_i\mid X_j),
\label{eq:intro-relative-contribution}
\end{equation}
where the conditional entropy is taken with respect to the natural factor $X_i\to X_j$.

\begin{theorem}
\label{thm:intro-relative}
For every $\mu\in\Mcal_G(X_1)$, $m\geq1$, and $2\leq j\leq k$,
there exists a measure
$\Lambda_m^{(j)}\in\Mcal_G(E_m^{(j)}(X_1))$ with barycenter $\mu$
whose image $\Lambda_{i,m}^{(j)}$ at level $i$ satisfies
\[
h_{\Lambda_{i,m}^{(j)}}(G,\Mcal(X_i))=
\begin{cases}
h_{\mu_j}(G,X_j)+m h_{\mu_i}(G,X_i\mid X_j),& i<j,\\
h_{\mu_i}(G,X_i),& i\geq j.
\end{cases}
\]
In fact, $\Lambda_{i,m}^{(j)}=(\Delta_i)_{\push}\mu_i$ for $i\geq j$.
Among invariant measures supported on $E_m^{(j)}(X_1)$ with barycenter
$\mu$, the minimum and maximum weighted entropies are
$h_\mu^{\ba}(G,\mathbf X)$ and $
h_\mu^{\ba}(G,\mathbf X)+(m-1)D_j^{\ba}(\mu)$, respectively. 
The maximum is attained by $\Lambda_m^{(j)}$.
For every $\varphi\in C(X_1)$,
\[
P^{\ba}(G,\mathbf E_m^{(j)},\widehat\varphi)
=\sup_{\mu\in\Mcal_G(X_1)}
\left\{h_\mu^{\ba}(G,\mathbf X)+(m-1)D_j^{\ba}(\mu)
+\int_{X_1}\varphi\,d\mu\right\}.
\]
\end{theorem}

The formulas in Theorem \ref{thm:intro-relative} quantify the contribution of the extensions above a chosen factor and also provide lower bounds for the induced tower. 
Combining this with the classical zero--infinity dichotomy for induced systems, we obtain the following result.
\begin{theorem}
    \label{thm:intro-entropy}
    Let $\mathbf X$ be the factor tower in \eqref{eq:intro-tower}, and let
    $\ba$ satisfy \eqref{eq:intro-weights}. Then
    $$
    h_{\mathrm{top}}^{\ba}(G,\Mcal\mathbf X)
    =
    \begin{cases}
        0,
        & \text{if } h_{\mathrm{top}}^{\ba}(G,\mathbf X)=0,\\[1mm]
        +\infty,
        & \text{if } h_{\mathrm{top}}^{\ba}(G,\mathbf X)>0.
    \end{cases}
    $$
    In particular, the weighted entropy of the induced tower
    is either zero or infinite.
\end{theorem}

The following result shows that on the induced tower,
positive weighted entropy forces infinite pressure for every continuous potential, whereas in the zero-entropy case the pressure reduces to the maximum of the potential integral.

\begin{theorem}
    \label{thm:intro-pressure}
    Let $\Phi\in C(\Mcal(X_1))$.
    \begin{enumerate}
        \item
        If $h_{\mathrm{top}}^{\ba}(G,\mathbf X)>0$, then
        $$
        P^{\ba}(G,\Mcal\mathbf X,\Phi)=+\infty.
        $$
        
        \item
        If $h_{\mathrm{top}}^{\ba}(G,\mathbf X)=0$, then
        $$
        P^{\ba}(G,\Mcal\mathbf X,\Phi)
        =
        \max_{\Lambda\in\Mcal_G(\Mcal(X_1))}
        \int_{\Mcal(X_1)}\Phi\,d\Lambda
        <+\infty.
        $$
        
        \item
        For every $\varphi\in C(X_1)$,
        \begin{equation}
            P^{\ba}(G,\Mcal\mathbf X,\widehat\varphi)
            \geq P^{\ba}(G,\mathbf X,\varphi).
            \label{eq:intro-pressure-monotonicity}
        \end{equation}
        Equality holds in \eqref{eq:intro-pressure-monotonicity} when
        $h_{\mathrm{top}}^{\ba}(G,\mathbf X)=0$.
        When $h_{\mathrm{top}}^{\ba}(G,\mathbf X)>0$, the pressure on the
        left-hand side is infinite.
    \end{enumerate}
\end{theorem}

For $\Z$-actions, let
$$
(X_1,T_1)\xrightarrow{\pi_1}(X_2,T_2)
\xrightarrow{\pi_2}\cdots
\xrightarrow{\pi_{k-1}}(X_k,T_k).
$$
be a finite tower of homeomorphisms, and let $\ba$ satisfy \eqref{eq:intro-weights}. We denote by $T_{i\push}$ the homeomorphism induced by $T_i$ on
$\Mcal(X_i)$. For a nonempty subset $Z \subset X$, we set
$$
E_m(Z) = e_{1,m}(Z^m),\qquad
\Mcal(Z)
=
\{\eta\in\Mcal(X_1):\supp\eta\subset Z\}.
$$
Note that when $Z$ is compact, the condition $\supp\eta\subset Z$ is equivalent to $\eta(Z)=1$.
First, suppose that $k=2$.
We have the following results of subsets.
\begin{theorem}
	\label{thm:covering-subset-laws}
	Let $Z\subset X_1$ be nonempty and let $\ba=(a_1,a_2)$ satisfy
	\eqref{eq:intro-weights}. Put $H=\htop^{\ba}(T_1,Z)$. Then
	\begin{align}
		\htop^{\ba}(T_{1\push},\Mcal(Z))
		&=\begin{cases}
			0, &\text{if } \htop^{\ba}(T_1,Z)=0,\\
			+\infty, &\text{if } \htop^{\ba}(T_1,Z)>0,
		\end{cases}
		\label{eq:covering-induced-dichotomy}\\
		\htop^{\ba}(T_{1\push},E_m(Z))&=m\htop^{\ba}(T_1,Z)\qquad(m\geq1).
		\label{eq:covering-empirical-formula}
	\end{align}
\end{theorem}

For the Feng--Huang weighted entropy $\hFH^{\ba}$, we return to finite factor towers of arbitrary length.
The following theorem describes the relation between the Feng--Huang weighted entropy of $Z$ and these two possible values.

\begin{theorem}
\label{thm:intro-subsets}
The following statements hold.
\begin{enumerate}
\item For every weight vector $\ba$ satisfying \eqref{eq:intro-weights} and every nonempty compact $Z\subset X_1$,
$$
\hFH^{\ba}(T_1,Z)>0 \quad\Longrightarrow\quad \hFH^{\ba}(T_{1\push},\Mcal(Z))=+\infty.
$$
\item
If, in addition, $T_1(Z)=Z$, then
$$
\hFH^{\ba}(T_{1\push},\Mcal(Z)) =
\begin{cases}
0,
& \text{if } \hFH^{\ba}(T_1,Z)=0,\\[1mm]
+\infty,
& \text{if } \hFH^{\ba}(T_1,Z)>0.
\end{cases}
$$
\item
There exists a nonempty compact subset $Z$ of the two-sided binary shift $(X,T)$, where $X=\{0,1\}^{\mathbb Z}$, such that
$$
\hFH^{\ba}(T,Z)=0
\quad\text{and}\quad
\hFH^{\ba}(T_{\push},\Mcal(Z))=+\infty
$$
for every integer $k\geq 2$ and every weight vector $\ba$ of length $k$ satisfying \eqref{eq:intro-weights}.
Here the weighted entropies are computed relative to the identity factor tower with $k$ copies of $(X,T)$ and its induced tower, respectively.
\end{enumerate}
\end{theorem}

Thus, positive Feng--Huang weighted entropy of $Z$ implies that $\hFH^{\ba}(T_{1\push},\Mcal(Z))=+\infty$. When $Z$ has zero weighted entropy, both values can occur: a singleton yields zero, whereas the compact subset in Theorem \ref{thm:intro-subsets}~(iii) yields $+\infty$. For a compact invariant subset $Z$, the empirical entropy formula also holds on the restricted tower formed by $Z_i=\tau_{i-1}(Z)$
\[
\hFH^{\ba}(T_{1\push},E_m(Z))
=m\hFH^{\ba}(T_1,Z)
\qquad(m\geq1),
\]
see Proposition \ref{prop:invariant-subset}. 
However, in the alternating-block example of Theorem \ref{thm:intro-subsets}~(iii), we have
$\hFH^{\ba}(T_{\push},E_2(Z)) = A\log2$, where $A=\sum_{i=1}^{k}a_i$; see Corollary
\ref{cor:noninvariant-empirical}. In particular, $E_2(Z)$ has finite positive weighted entropy, while $\Mcal(Z)$ has infinite Feng--Huang weighted entropy.

The paper is organized as follows. In Section \ref{sec:preliminaries}, we recall the definitions of weighted entropy and pressure and establish the entropy formulas for finite-fiber extensions and relative products needed below.
In Section \ref{sec:entropy-pressure},   we determine the entropy extrema at a fixed barycenter, derive the pressure formulas for empirical towers, and characterize the corresponding equilibrium states.
We study relative empirical towers in Subsection \ref{sec:relative-empirical}, and we establish the entropy and pressure classifications for the full induced tower in Subsections  \ref{sec:entropy} and  \ref{sec:pressure}.
In Section \ref{sec:consequences}, we specialize these results to the discrete-time setting. Specifically, in Subsection \ref{sec:covering-subsets}, we determine the covering weighted entropies of $E_m(Z)$ and $\Mcal(Z)$ for every nonempty subset $Z$ in the case of a single factor map.
Finally, in Subsection \ref{sec:subsets}, we consider finite factor towers of arbitrary length. We study the Feng--Huang weighted entropy of compact subsets, compare the two definitions via an alternating-block construction, and prove that the Feng--Huang weighted entropy of $\Mcal(Z)$ is either zero or infinite for every nonempty compact subset $Z$.

\section{Preliminaries}
\label{sec:preliminaries}
Throughout the paper, let $G$ be a countably infinite discrete amenable
group. We write $\Fcal(G)$ for the family of nonempty finite subsets
of $G$ and fix a F{\o}lner sequence $\{F_n\}_{n\geq1}$ in $G$.
All ambient spaces are compact and metrizable, and all measures are
Borel probability measures. 
By a $G$-system $(X,G)$, we mean a
space $X$ equipped with a continuous left action of $G$ by homeomorphisms. We write $\Mcal_G(X)$ for the compact convex set of $G$-invariant measures on $X$, equipped with the weak$^*$ topology.
For $\mu\in\Mcal_G(X)$, we write $h_\mu(G,X)$ for its
measure-theoretic entropy.
The classical variational principle gives
\begin{equation}
    \htop(G,X)=\sup_{\mu\in\Mcal_G(X)}h_\mu(G,X).
    \label{eq:ordinary-variational-principle}
\end{equation}
We refer to \cite{OrnsteinWeiss1987} for background on entropy theory
for amenable group actions. In the rest of this section, we first recall weighted pressure and the induced tower, and then establish the finite-fiber and relative product entropy formulas needed below.

\subsection{Weighted topological pressure and entropy}

Let $\mathbf X$ be the factor tower in \eqref{eq:intro-tower},
and fix a compatible metric $d_i$ on $X_i$ for each $1\leq i\leq k$.
For $F\in\Fcal(G)$ and $f\in C(X_1)$, write
$$
d_{i,F}(x,y)=\max_{g\in F}d_i(gx,gy),
\qquad
S_Ff(x)=\sum_{g\in F}f(gx).
$$

We recall the recursive covering definition of weighted topological
pressure and entropy due to Yin and Xiao
\cite[Definitions~2.2 and~2.4]{YinXiao2024}, which extends
Tsukamoto's approach \cite{Tsukamoto2023} to finite factor towers of amenable group actions.
Fix $\btheta=(\theta_1,\ldots,\theta_{k-1})\in(0,1]^{k-1}$.
Given $f\in C(X_1)$, $F\in\Fcal(G)$, and $\eps>0$,
define, for $\Omega\subset X_1$,
\begin{align*}
    Q_1^{\btheta}(\Omega,f,F,\eps)
    =\inf\biggl\{\sum_{j=1}^N
    \exp\!\left(\sup_{x\in U_j}S_Ff(x)\right):
    &\ \Omega\subset\bigcup_{j=1}^N U_j,\ 
    U_j\subset X_1\text{ open},
    \\[-1mm]
    &\ \diam(U_j,d_{1,F})<\eps\biggr\}.
\end{align*}
For $1\leq i<k$ and $\Omega\subset X_{i+1}$, define recursively
\begin{align*}
    Q_{i+1}^{\btheta}(\Omega,f,F,\eps)
    =\inf\biggl\{
    &\sum_{j=1}^N
    \bigl[Q_i^{\btheta}(\pi_i^{-1}(V_j),f,F,\eps)\bigr]^{\theta_i}:
    \ \Omega\subset\bigcup_{j=1}^N V_j,
    \\[-1mm]
    &V_j\subset X_{i+1}\text{ open},\ 
    \diam(V_j,d_{i+1,F})<\eps\biggr\}.
\end{align*}
Set
\begin{align*}
    Q^{\btheta}(\mathbf X,f,F,\eps)
    &=Q_k^{\btheta}(X_k,f,F,\eps),\\
    P^{\btheta}(G,\mathbf X,f)
    &=\lim_{\eps\downarrow0}\lim_{n\to\infty}
    \frac{1}{|F_n|}\log
    Q^{\btheta}(\mathbf X,f,F_n,\eps).
\end{align*}
For each $\eps>0$, the limit $ \lim\limits_{n\to\infty}
\frac{1}{|F_n|}\log
Q^{\btheta}(\mathbf X,f,F_n,\eps) $ exists and is independent of
the choice of F{\o}lner sequence by the Ornstein--Weiss lemma;
see \cite[Remark~2.3]{YinXiao2024}.
Moreover, the resulting pressure is independent of the choice of compatible
metrics on the spaces $X_i$.

To relate this definition to the weight vector $\ba$ in
\eqref{eq:intro-weights}, set
\begin{equation}
    A_i=\sum_{j=1}^i a_j,
    \quad A=A_k,
    \quad w_i=\frac{a_i}{A},
    \quad b_i=\sum_{j=1}^i w_j,
    \quad \theta_i=\frac{b_i}{b_{i+1}}.
    \label{eq:weight-conversion}
\end{equation}
Since $a_1>0$, we have $b_i>0$ for $1\leq i\leq k$ and
$0<\theta_i\leq1$ for $1\leq i<k$.
The probability vector corresponding to $\btheta$ in
Yin and Xiao's formulation is $\bw=(w_1,\ldots,w_k)$.

\begin{definition}
    \label{def:weighted-pressure}
    For $\varphi\in C(X_1)$, the $\ba$-weighted topological pressure
    and entropy of $\mathbf{X}$ are defined by
    \begin{align}
        P^{\ba}(G,\mathbf X,\varphi)
        &=A P^{\btheta}\!\left(G,\mathbf X,\frac{\varphi}{a_1}\right),
        \label{eq:weighted-pressure-definition}\\
        h_{\mathrm{top}}^{\ba}(G,\mathbf X)
        &=P^{\ba}(G,\mathbf X,0).\nonumber
    \end{align}
    For $\mu\in\Mcal_G(X_1)$, the $\ba$-weighted measure-theoretic
    entropy is defined by
    $$
    h_\mu^{\ba}(G,\mathbf X)
    =\sum_{i=1}^k a_i h_{\mu_i}(G,X_i),
    \quad\text{where }
    \mu_i=(\tau_{i-1})_{\push}\mu.
    $$
\end{definition}

In the weighted measure-theoretic entropy sums above, we use the convention
$0\cdot(+\infty)=0$.
The normalization in \eqref{eq:weighted-pressure-definition}
ensures that the integral of the potential has coefficient
$1$ in the variational principle.
With this normalization, the variational principle of Yin and Xiao
can be stated as follows.

\begin{theorem}
    \label{thm:weighted-variational-principle}
    For every $\varphi\in C(X_1)$,
    \begin{equation}
        P^{\ba}(G,\mathbf X,\varphi)
        =\sup_{\mu\in\Mcal_G(X_1)}
        \left\{h_\mu^{\ba}(G,\mathbf X)
        +\int_{X_1}\varphi\,d\mu\right\}.
        \label{eq:weighted-pressure-VP}
    \end{equation}
    In particular,
    \begin{equation}
        h_{\mathrm{top}}^{\ba}(G,\mathbf X)
        =\sup_{\mu\in\Mcal_G(X_1)}h_\mu^{\ba}(G,\mathbf X).
        \label{eq:weighted-entropy-VP}
    \end{equation}
\end{theorem}
\begin{proof}
	By \cite[Theorem~2.5]{YinXiao2024} and
	\eqref{eq:weighted-pressure-definition},
	\begin{align*}
		P^{\ba}(G,\mathbf X,\varphi)
		&=A\sup_{\mu\in\Mcal_G(X_1)}
		\left\{\sum_{i=1}^k w_i h_{\mu_i}(G,X_i)
		+\frac{w_1}{a_1}\int\varphi\,d\mu\right\}\\
		&=\sup_{\mu\in\Mcal_G(X_1)}
		\left\{\sum_{i=1}^k a_i h_{\mu_i}(G,X_i)
		+\int\varphi\,d\mu\right\},
	\end{align*}
	since $Aw_i=a_i$ and $Aw_1/a_1=1$.
	Setting $\varphi=0$ yields the entropy formula.
\end{proof}

\subsection{The induced tower on spaces of probability measures}

For a compact metrizable space $X$, let $\Mcal(X)$ denote the
space of Borel probability measures on $X$, equipped with the
weak$^*$ topology.
The space $\Mcal(X)$ is compact and metrizable.
A continuous $G$-action on $X$ induces a continuous action on
$\Mcal(X)$ by push-forward, i.e.,
$$
g_{\push}\eta=\eta\circ g^{-1},
\qquad g\in G,\quad \eta\in\Mcal(X).
$$
For each factor map $\pi_i:X_i\to X_{i+1}$, the induced map
$$
\widehat\pi_i:=(\pi_i)_{\push}:
\Mcal(X_i)\longrightarrow\Mcal(X_{i+1})
$$
is continuous, surjective, and $G$-equivariant.
Continuity follows from the definition of the weak$^*$ topology,
and equivariance follows from that of $\pi_i$, i.e.,
$$
\widehat\pi_i(g_{\push}\eta)
=g_{\push}\bigl(\widehat\pi_i(\eta)\bigr),
\qquad g\in G,\quad \eta\in\Mcal(X_i).
$$
To see that $\widehat\pi_i$ is surjective, note that its image
is compact and contains every finitely supported probability
measure on $X_{i+1}$.
Since such measures are dense in $\Mcal(X_{i+1})$, the image
is all of $\Mcal(X_{i+1})$.
Thus the induced tower $\Mcal\mathbf X$ in
\eqref{eq:intro-induced-tower} is a finite factor tower.
The induced maps also satisfy
$$
\widehat\tau_{i-1}:=(\tau_{i-1})_{\push}
=\widehat\pi_{i-1}\circ\cdots\circ\widehat\pi_1,
\qquad 2\leq i\leq k,
$$
and we set
$\widehat\tau_0=\mathrm{id}_{\Mcal(X_1)}$.

Applying Definition \ref{def:weighted-pressure} 
to $\Mcal\mathbf X$, we write
$P^{\ba}(G,\Mcal\mathbf X,\Phi)$ for the $\ba$-weighted
topological pressure of $\Phi\in C(\Mcal(X_1))$ on the induced tower.
The corresponding $\ba$-weighted topological entropy is
$$
h_{\mathrm{top}}^{\ba}(G,\Mcal\mathbf X)
=P^{\ba}(G,\Mcal\mathbf X,0).
$$
For $\Lambda\in\Mcal_G(\Mcal(X_1))$, the $\ba$-weighted
measure-theoretic entropy is
\begin{align*}
    h_\Lambda^{\ba}(G,\Mcal\mathbf X)
    =\sum_{i=1}^k a_i h_{\Lambda_i}(G,\Mcal(X_i)),
    \quad\text{where }
    \Lambda_i=(\widehat\tau_{i-1})_{\push}\Lambda.
\end{align*}
Applying Theorem \ref{thm:weighted-variational-principle} to the
induced tower yields, for every $\Phi\in C(\Mcal(X_1))$,
\begin{equation}
    P^{\ba}(G,\Mcal\mathbf X,\Phi)
    =\sup_{\Lambda\in\Mcal_G(\Mcal(X_1))}
    \left\{h_\Lambda^{\ba}(G,\Mcal\mathbf X)
    +\int_{\Mcal(X_1)}\Phi\,d\Lambda\right\}.
    \label{eq:induced-pressure-VP}
\end{equation}
In particular,
\begin{equation}
    h_{\mathrm{top}}^{\ba}(G,\Mcal\mathbf X)
    =\sup_{\Lambda\in\Mcal_G(\Mcal(X_1))}
    h_\Lambda^{\ba}(G,\Mcal\mathbf X).
    \label{eq:induced-entropy-VP}
\end{equation}

We introduce the Dirac embeddings and the barycenter map.
For $1\leq i\leq k$, the Dirac embedding is defined by
\begin{equation}
    \Delta_i:X_i\longrightarrow\Mcal(X_i),
    \qquad \Delta_i(x)=\delta_x.
    \label{eq:Dirac-embedding}
\end{equation}
Each $\Delta_i$ is a topological embedding and is $G$-equivariant, i.e., $
\Delta_i(gx)=\delta_{gx}
=g_{\push}\delta_x
=g_{\push}\bigl(\Delta_i(x)\bigr)$ for all $g\in G,\ x\in X_i$.
Moreover, these embeddings satisfy
\begin{equation}
	\widehat\tau_{i-1}\circ\Delta_1
	=\Delta_i\circ\tau_{i-1},
	\qquad 1\leq i\leq k.
	\label{eq:Dirac-tower-compatibility}
\end{equation}
The barycenter map
$$
b:\Mcal(\Mcal(X_1))\longrightarrow\Mcal(X_1)
$$
is defined by
\begin{equation}
    \int_{X_1}\psi\,d b(\Lambda)
    =\int_{\Mcal(X_1)}
    \left(\int_{X_1}\psi\,d\eta\right)d\Lambda(\eta),
    \qquad \psi\in C(X_1).
    \label{eq:barycenter-definition}
\end{equation}
Indeed, for each $\Lambda\in\Mcal(\Mcal(X_1))$, the right-hand side
defines a positive linear functional on $C(X_1)$ taking the value $1$ at the constant function $1$.
By the Riesz representation theorem, there exists a unique
measure $b(\Lambda)\in\Mcal(X_1)$ satisfying
\eqref{eq:barycenter-definition}.
It also follows from \eqref{eq:barycenter-definition}  that $b$ is continuous and affine.
Moreover, $b$ is $G$-equivariant, i.e., 
$$
b\bigl((g_{\push})_{\push}\Lambda\bigr)
=g_{\push}b(\Lambda),
\qquad g\in G,\quad
\Lambda\in\Mcal(\Mcal(X_1)),
$$
where $(g_{\push})_{\push}$ denotes the push-forward on
$\Mcal(\Mcal(X_1))$ induced by the map
$g_{\push}:\Mcal(X_1)\to\Mcal(X_1)$.
Consequently, $b(\Lambda)$ is $G$-invariant whenever
$\Lambda$ is $G$-invariant.

For any compact metrizable space $X$, denote by $b_X$ the
corresponding barycenter map, with $b=b_{X_1}$. These barycenters are compatible with every factor map. Indeed, for every $\psi\in C(X_i)$, we have
\begin{align*}
	\int_{X_i}\psi\,
	d b_{X_i}\bigl((\widehat\tau_{i-1})_{\push}\Lambda\bigr)
	&=
	\int_{\Mcal(X_i)}
	\left(\int_{X_i}\psi\,d\nu\right)
	d\bigl((\widehat\tau_{i-1})_{\push}\Lambda\bigr)(\nu)\\
	&=
	\int_{\Mcal(X_1)}
	\left(\int_{X_i}\psi\,d\bigl((\tau_{i-1})_{\push}\eta\bigr)\right)
	d\Lambda(\eta)\\
	&=
	\int_{\Mcal(X_1)}
	\left(\int_{X_1}\psi\circ\tau_{i-1}\,d\eta\right)
	d\Lambda(\eta)\\
	&=
	\int_{X_1}\psi\circ\tau_{i-1}\,db(\Lambda)=
	\int_{X_i}\psi\,d\bigl((\tau_{i-1})_{\push}b(\Lambda)\bigr).
\end{align*}
Since $\psi$ is arbitrary, we have
\begin{equation}
	b_{X_i}\bigl((\widehat\tau_{i-1})_{\push}\Lambda\bigr)
	=(\tau_{i-1})_{\push}b(\Lambda),
	\qquad 1\leq i\leq k.
	\label{eq:barycenter-factor-compatibility}
\end{equation}

We also recall the classical entropy dichotomy for induced systems.
For $\Z$-actions, the positive entropy case is due to
Bauer and Sigmund \cite{BauerSigmund1975}, and the zero entropy case is due to Glasner and Weiss
\cite[Theorem~A]{GlasnerWeiss1995}.
The following dichotomy for countably infinite discrete amenable
group actions is stated explicitly in
\cite[Introduction, (1.1)]{ShiZhang2025}.

\begin{proposition}
    \label{prop:ordinary-induced-dichotomy}
    Let $G$ be a countably infinite discrete amenable group,
    and let $(X,G)$ be a compact metrizable $G$-system.
    Then
    \begin{align*}
        \htop(G,\Mcal(X))=
        \begin{cases}
            0, &\text{if } \htop(G,X)=0,\\
            +\infty, &\text{if } \htop(G,X)>0.
        \end{cases}
    \end{align*}
\end{proposition}


\subsection{Finite-fiber extensions and relative products}
\label{sec:relative-preliminaries}

Let $p:(U,\nu,G)\to(V,\lambda,G)$ be a measure-preserving factor map
between standard probability systems. We write
$h_\nu(G,U\mid V)$ for the entropy relative to
$p^{-1}\Bcal(V)$. If $\alpha$ is a finite measurable partition of $U$,
then
\[
h_\nu(G,\alpha\mid V)
=\lim_{n\to\infty}\frac1{|F_n|}
H_\nu\!\left(\bigvee_{g\in F_n}g^{-1}\alpha
\,\middle|\,p^{-1}\Bcal(V)\right),
\]
and $h_\nu(G,U\mid V)$ is the supremum over such partitions.
The Abramov--Rokhlin formula for amenable group actions
\cite{WardZhang1992} gives
\begin{equation}
h_\nu(G,U)=h_\lambda(G,V)+h_\nu(G,U\mid V).
\label{eq:relative-addition}
\end{equation}
The following lemma shows that factor maps with uniformly bounded
finite-fibers have zero relative entropy and hence preserve
measure-theoretic entropy.

\begin{lemma}
\label{lem:finite-fiber-entropy}
Suppose that $p:U\to V$ is a factor map of compact metrizable
$G$-systems and that $\#p^{-1}(v)\leq N$ for all $v\in V$, where
$N<\infty$. For every $\nu\in\Mcal_G(U)$ and
$\lambda=p_{\push}\nu$,
\[
h_\nu(G,U\mid V)=0,
\qquad h_\nu(G,U)=h_\lambda(G,V).
\]
\end{lemma}
\begin{proof}
	Disintegrate $\nu=\int_V\nu_v\,d\lambda(v)$ over $p$.
	For every finite measurable partition $\alpha$ and finite
	nonempty $F\subset G$,
	\[
	0\leq H_\nu(\alpha_F\mid p^{-1}\Bcal(V))
	=\int_V H_{\nu_v}(\alpha_F)\,d\lambda(v)\leq\log N,
	\qquad \alpha_F=\bigvee_{g\in F}g^{-1}\alpha.
	\]
	Since $|F_n|\to\infty$, we have
	$h_\nu(G,U\mid V)=0$.
	Combining this with \eqref{eq:relative-addition} completes the proof.
\end{proof}


Let $p:(U,\nu,G)\to(V,\lambda,G)$ be a measure-preserving factor
map, and let $m\geq1$. Define
\[
U_V^m
=\{(u_1,\ldots,u_m)\in U^m:
p(u_1)=\cdots=p(u_m)\}.
\]
The group $G$ acts diagonally on $U_V^m$ by $
g\cdot(u_1,\ldots,u_m)=(gu_1,\ldots,gu_m).$ This action preserves $U_V^m$, since $
p(gu_1)=gp(u_1)=\cdots=gp(u_m)=p(gu_m).$ 
The common factor map $q:U_V^m\to V$ is defined by
\[
q(u_1,\ldots,u_m)=p(u_1)=\cdots=p(u_m),
\]
and is $G$-equivariant, i.e., $
q\bigl(g\cdot(u_1,\ldots,u_m)\bigr)
=gq(u_1,\ldots,u_m).$ 
For $1\leq r\leq m$, let $\operatorname{pr}_r:U_V^m\to U$
be the $r$th coordinate projection, so that
$q=p\circ\operatorname{pr}_r$.
A {\it self-joining} over $V$ is a $G$-invariant probability measure
$\rho$ on $U_V^m$ satisfying
\[
(\operatorname{pr}_r)_{\push}\rho=\nu,
\qquad 1\leq r\leq m.
\]
If $\nu=\int\nu_v\,d\lambda(v)$ is a disintegration of $\nu$ over $V$, then the {\it relatively
independent self-joining} is $
\rho^{\mathrm{ind}}=\int_V\nu_v^{\otimes m}\,d\lambda(v).$ 
Indeed, for every $g\in G$, 
$g_{\push}\nu_v=\nu_{gv}$ for almost every $v \in V$.
Consequently,
\[
(g^{\times m})_{\push}\rho^{\mathrm{ind}}
=\int_V\nu_{gv}^{\otimes m}\,d\lambda(v)
=\rho^{\mathrm{ind}},\qquad
(\operatorname{pr}_r)_{\push}\rho^{\mathrm{ind}}=\nu.
\]
The conditional measures are supported on $(p^{-1}(v))^m$, so
$\rho^{\mathrm{ind}}$ is a self-joining over $V$.

The following lemma gives relative entropy bounds for self-joinings,
with the upper bound attained by the relatively independent self-joining.

\begin{lemma}
\label{lem:relative-product-entropy}
For every self-joining $\rho$ over $V$, 
\begin{equation}
h_\nu(G,U\mid V)
\leq h_\rho(G,U_V^m\mid V)
\leq m h_\nu(G,U\mid V).
\label{eq:relative-joining-bounds}
\end{equation}
For the relatively independent self-joining,
\begin{equation}
h_{\rho^{\mathrm{ind}}}(G,U_V^m\mid V)
=m h_\nu(G,U\mid V).
\label{eq:relative-product-entropy}
\end{equation}
\end{lemma}

\begin{proof}
	For $1\leq r\leq m$, let $\operatorname{pr}_r:U_V^m\to U$ be the $r$th coordinate projection, let $\nu=\int\nu_v\,d\lambda(v)$ be a disintegration of $\nu$ over $V$  and set $
	\mathcal C=q^{-1}\Bcal(V)$ and $\mathcal D=p^{-1}\Bcal(V)$.

	For any self-joining $\rho$ with disintegration $\rho=\int_V\rho_v\,d\lambda(v)$ over $V$, the uniqueness of disintegration gives $(\operatorname{pr}_r)_{\push}\rho_v=\nu_v$
	almost everywhere. For a finite partition $\alpha$ of $U$, set
	$\alpha^{[m]}=\bigvee_{r=1}^m \operatorname{pr}_r^{-1}\alpha$. Then
	\begin{align*}
		H_\rho((\alpha^{[m]})_F\mid\mathcal C)
		&\leq\sum_{r=1}^mH_\rho(\operatorname{pr}_r^{-1}\alpha_F\mid\mathcal C)
		=mH_\nu(\alpha_F\mid\mathcal D),\\
		H_{\rho^{\mathrm{ind}}}((\alpha^{[m]})_F\mid\mathcal C)
		&=\int_V H_{\nu_v^{\otimes m}}((\alpha^{[m]})_F)\,d\lambda(v)
		=mH_\nu(\alpha_F\mid\mathcal D).
	\end{align*}
	Thus,
	we obtain
	\begin{align}
		h_\rho(G,\alpha^{[m]}\mid V)
		&=\lim_{n\to\infty}\frac{1}{|F_n|}
		H_\rho((\alpha^{[m]})_{F_n}\mid\mathcal C)\nonumber\\
		&\leq m\lim_{n\to\infty}\frac{1}{|F_n|}
		H_\nu(\alpha_{F_n}\mid\mathcal D)
		=m h_\nu(G,\alpha\mid V),\label{eq:entropy-selfjoining}
	\end{align}
	and
	\begin{align}
		h_{\rho^{\mathrm{ind}}}(G,\alpha^{[m]}\mid V)
		&=\lim_{n\to\infty}\frac{1}{|F_n|}
		H_{\rho^{\mathrm{ind}}}((\alpha^{[m]})_{F_n}\mid\mathcal C)\nonumber\\
		&=m\lim_{n\to\infty}\frac{1}{|F_n|}
		H_\nu(\alpha_{F_n}\mid\mathcal D)
		=m h_\nu(G,\alpha\mid V).\label{eq:entropy-rel-ind-selfjoining}
	\end{align}
	
	Choose increasing finite partitions $\alpha_s$ generating
	$\Bcal(U)$ modulo $\nu$, and put
	\[
	\mathcal A=\sigma\left(\bigcup_{s\geq1}\alpha_s\right),
	\qquad
	\beta_s=\alpha_s^{[m]}
	=\bigvee_{r=1}^m\operatorname{pr}_r^{-1}\alpha_s.
	\]
	For every $B\in\Bcal(U)$, there exists $B'\in\mathcal A$ such
	that $\nu(B\triangle B')=0$. Since $(\operatorname{pr}_r)_{\push}\rho=\nu$,
	\[
	\rho\left(
	\operatorname{pr}_r^{-1}(B)
	\triangle\operatorname{pr}_r^{-1}(B')
	\right)
	=\nu(B\triangle B')=0,
	\qquad 1\leq r\leq m.
	\]
	Consequently,
	\[
	\sigma\left(\bigcup_{s\geq1}\beta_s\right)
	=
	\bigvee_{r=1}^m\operatorname{pr}_r^{-1}\mathcal A
	=
	\Bcal(U_V^m)
	\quad\bmod\rho.
	\]
	This holds for every self-joining under consideration, including
	$\rho^{\mathrm{ind}}$.
	By martingale convergence, for every finite measurable partition
	$\gamma$ of $U_V^m$, $	H_\rho(\gamma\mid\beta_s)\to0$.
	Moreover, we have
	\[
	H_\rho(\gamma_F\mid\mathcal C)
	\leq H_\rho((\beta_s)_F\mid\mathcal C)
	+|F|H_\rho(\gamma\mid\beta_s).
	\]
	Taking $F=F_n$ and passing to the corresponding limit yields
	\[
	h_\rho(G,\gamma\mid V)
	\leq h_\rho(G,\beta_s\mid V)
	+H_\rho(\gamma\mid\beta_s).
	\]
	Letting $s\to\infty$ and taking the supremum over $\gamma$, we obtain
	\[
	h_\rho(G,U_V^m\mid V)
	=\sup_s h_\rho(G,\beta_s\mid V).
	\]
	By the choice of the $\alpha_s$, we have $
	h_\nu(G,U\mid V)
	=\sup_s h_\nu(G,\alpha_s\mid V)$. Therefore, it follows from
	\eqref{eq:entropy-selfjoining} and \eqref{eq:entropy-rel-ind-selfjoining} that
	\begin{align*}
		h_\rho(G,U_V^m\mid V)
		\leq m\sup_s h_\nu(G,\alpha_s\mid V)
		=m h_\nu(G,U\mid V),
    \end{align*}
    and
    \begin{align*}
		h_{\rho^{\mathrm{ind}}}(G,U_V^m\mid V)
		&=\sup_s h_{\rho^{\mathrm{ind}}}(G,\beta_s\mid V)\\
		&=m\sup_s h_\nu(G,\alpha_s\mid V)
		=m h_\nu(G,U\mid V).
	\end{align*}
	
	Finally, for every finite measurable partition $\alpha$ of $U$,
	the first coordinate projection gives
	\[
	h_\rho(G,U_V^m\mid V)
	\geq h_\rho(G,\operatorname{pr}_1^{-1}\alpha\mid V)
	=h_\nu(G,\alpha\mid V).
	\]
	Taking the supremum over $\alpha$ proves the lower bound in
	\eqref{eq:relative-joining-bounds}.
\end{proof}

\section{Weighted entropy and pressure of the induced tower}
\label{sec:entropy-pressure}

In this section, we first determine the possible weighted entropies of invariant measures supported on an empirical measure tower with a prescribed barycenter. 
The resulting extremal formula gives its exact weighted pressure and entropy. 
We then impose a common coordinate at a chosen factor level and use relative independence to identify the corresponding entropy extrema and pressure. 
Finally, using these formulas, we establish the weighted entropy dichotomy and pressure classification for the induced tower.

\subsection{Empirical measure towers and fixed barycenters}
\label{sec:empirical}

\begin{definition}
\label{def:empirical-tower}
For $m\geq1$ and $1\leq i\leq k$, set
\[
e_{i,m}:X_i^m\longrightarrow\Mcal(X_i),\qquad
e_{i,m}(x_1,\ldots,x_m)=\frac1m\sum_{r=1}^m\delta_{x_r},
\]
and let $E_m(X_i)=e_{i,m}(X_i^m)$. The tower formed by these spaces
and the restrictions of $\widehat\pi_i$ is denoted by $\mathbf E_m$.
For $\mu\in\Mcal_G(X_1)$, define
\[
\mathscr Q_m(\mu)=
\{\Lambda\in\Mcal_G(E_m(X_1)):b(\Lambda)=\mu\}.
\]
\end{definition}

The maps $e_{i,m}$ are continuous and satisfy
\begin{align}
e_{i,m}\circ g^{\times m}&=g_{\push}\circ e_{i,m},
\label{eq:empirical-equivariance}\\
\widehat\tau_{i-1}\circ e_{1,m}
&=e_{i,m}\circ\tau_{i-1}^{\times m}.
\label{eq:empirical-tower-compatibility}
\end{align}
Consequently, every $E_m(X_i)$ is compact and invariant, and the
restricted factor maps are surjective. This shows that $\mathbf E_m$
is a factor tower. Each fiber of $e_{i,m}$ is a permutation orbit,
and hence contains at most $m!$ points. Notice that $E_m(X_i)$ need
not be finite, and its atomic masses are integer multiples of $1/m$.
It is generally a proper subset of the space of probability measures
supported on at most $m$ points.
Although $E_m(X_i)\subset E_{rm}(X_i)$ for integers $r\geq1$, there
is no general inclusion $E_m(X_i)\subset E_{m+1}(X_i)$.

To estimate entropy at a fixed barycenter, we first construct
permutation-invariant lifts through the empirical map.
\begin{lemma}
\label{lem:symmetric-empirical-lift}
Let $(X,G)$ be a compact metrizable system, let
$e_m:X^m\to E_m(X)$ be the empirical map, and let
$\Lambda\in\Mcal_G(E_m(X))$. There exists a permutation-invariant
measure $\rho\in\Mcal_G(X^m)$ such that
$(e_m)_{\push}\rho=\Lambda$ and every coordinate marginal of
$\rho$ equals $b_X(\Lambda)$.
\end{lemma}

\begin{proof}
	Let $S_m$ act on $X^m$ by coordinate permutations. Since the
	fibers of $e_m$ are precisely the $S_m$-orbits, the formula
	\[
	K(e_m(\boldsymbol x))
	=\frac1{m!}\sum_{\sigma\in S_m}\delta_{\sigma\boldsymbol x}
	\]
	is independent of the representative $\boldsymbol x$.
	For $f\in C(X^m)$,
	\[
	\left(\eta\mapsto\int f\,dK(\eta)\right)\circ e_m
	=\frac1{m!}\sum_{\sigma\in S_m}f\circ\sigma.
	\]
	The right-hand side is continuous and constant on fibers.
	Since $e_m$ is a quotient map, $K$ is weak$^*$-continuous.
	
	Let $p_r:X^m\to X$ be the $r$th coordinate projections. For
	$\eta\in E_m(X)$, $\sigma\in S_m$, and $g\in G$,
	\[
	(e_m)_{\push}K(\eta)=\delta_\eta,\quad
	\sigma_{\push}K(\eta)=K(\eta),\quad
	K(g_{\push}\eta)=(g^{\times m})_{\push}K(\eta),\quad
	(p_r)_{\push}K(\eta)=\eta.
	\]
	The last identity follows because each coordinate occurs
	$(m-1)!$ times in the permutation average. Define
	$\rho=\int K(\eta)\,d\Lambda(\eta)$. Integration of these
	identities, together with invariance of $\Lambda$, gives
	\[
	(e_m)_{\push}\rho=\Lambda,\quad
	\sigma_{\push}\rho=\rho,\quad
	(g^{\times m})_{\push}\rho=\rho,\quad
	(p_r)_{\push}\rho=\int\eta\,d\Lambda(\eta)=b_X(\Lambda).
	\]
\end{proof}

We next apply the empirical maps to independent products to obtain
the following result.
\begin{proposition}
\label{prop:empirical-amplification}
Let $\mu\in\Mcal_G(X_1)$ and $m\geq1$. Define
\begin{align*}
\Lambda_m=(e_{1,m})_{\push}(\mu^{\otimes m}),
\qquad
\Lambda_{i,m}=(\widehat\tau_{i-1})_{\push}\Lambda_m.
\end{align*}
Then $\Lambda_m\in\mathscr Q_m(\mu)$ and, for every $i$,
\begin{align*}
\Lambda_{i,m}&=(e_{i,m})_{\push}(\mu_i^{\otimes m}),
\\
h_{\Lambda_{i,m}}(G,\Mcal(X_i))&=m h_{\mu_i}(G,X_i).
\end{align*}
Consequently,
\begin{align}
h_{\Lambda_m}^{\ba}(G,\Mcal\mathbf X)
&=m h_\mu^{\ba}(G,\mathbf X),
\label{eq:empirical-weighted-entropy}\\
b(\Lambda_m)&=\mu.
\label{eq:empirical-barycenter}
\end{align}
\end{proposition}

\begin{proof}
	By the equivariance of $e_{i,m}$ and \eqref{eq:empirical-tower-compatibility}, we have
	$\Lambda_m\in\Mcal_G(E_m(X_1))$ and
	$
	\Lambda_{i,m}=(e_{i,m})_{\push}(\mu_i^{\otimes m})$.
	Since $\#e_{i,m}^{-1}(\eta)\leq m!$, Lemmas
	\ref{lem:finite-fiber-entropy} and \ref{lem:relative-product-entropy}  yield
	\[
	h_{\Lambda_{i,m}}(G,\Mcal(X_i))
	=h_{\mu_i^{\otimes m}}(G,X_i^m)=m h_{\mu_i}(G,X_i).
	\]
	Summing with weights $a_i$ gives
	\eqref{eq:empirical-weighted-entropy}. For $\psi\in C(X_1)$,
	\begin{align*}
		\int_{X_1}\psi\,db(\Lambda_m)
		&=\int_{X_1^m}\left(\int_{X_1}\psi\,
		de_{1,m}(x_1,\ldots,x_m)\right)d\mu^{\otimes m}\\
		&=\frac1m\sum_{r=1}^m\int_{X_1^m}\psi(x_r)\,d\mu^{\otimes m}
		=\int_{X_1}\psi\,d\mu.
	\end{align*}
	Hence $b(\Lambda_m)=\mu$ and $\Lambda_m\in\mathscr Q_m(\mu)$.
\end{proof}

\begin{theorem}
\label{thm:empirical-barycenter-extrema}
For $\mu\in\Mcal_G(X_1)$ and $m\geq1$, the set
$\mathscr Q_m(\mu)$ is nonempty, compact, and convex. Every
$\Lambda\in\mathscr Q_m(\mu)$ satisfies, at each factor level,
\begin{equation}
h_{\mu_i}(G,X_i)
\leq h_{\Lambda_i}(G,\Mcal(X_i))
\leq m h_{\mu_i}(G,X_i).
\label{eq:empirical-level-bounds}
\end{equation}
Let $c=h_\mu^{\ba}(G,\mathbf X)$. Then
\begin{equation}
\min_{\Lambda\in\mathscr Q_m(\mu)}
h_\Lambda^{\ba}(G,\Mcal\mathbf X)=c,
\qquad
\max_{\Lambda\in\mathscr Q_m(\mu)}
h_\Lambda^{\ba}(G,\Mcal\mathbf X)=mc.
\label{eq:empirical-barycenter-extrema}
\end{equation}
The extrema are attained by $(\Delta_1)_{\push}\mu$ and
$(e_{1,m})_{\push}(\mu^{\otimes m})$, respectively.
If $c<\infty$, the set of all these entropy values is $[c,mc]$.
If $c=\infty$, every measure in $\mathscr Q_m(\mu)$ has infinite
weighted entropy.
\end{theorem}

\begin{proof}
	The measure $\Lambda^0=(\Delta_1)_{\push}\mu$ belongs to
	$\mathscr Q_m(\mu)$. Continuity and affinity of $b$ show that
	$\mathscr Q_m(\mu)$ is compact and convex.
	
	For $\Lambda\in\mathscr Q_m(\mu)$, let $\rho$ be the lift in Lemma
	\ref{lem:symmetric-empirical-lift} and put
	$\rho_i=(\tau_{i-1}^{\times m})_{\push}\rho$.
	Its coordinate marginals are $\mu_i$, and
	$(e_{i,m})_{\push}\rho_i=\Lambda_i$. Therefore Lemmas
	\ref{lem:finite-fiber-entropy} and \ref{lem:relative-product-entropy} give
	\[
	h_{\mu_i}(G,X_i)
	\leq h_{\rho_i}(G,X_i^m)
	=h_{\Lambda_i}(G,\Mcal(X_i))
	\leq m h_{\mu_i}(G,X_i).
	\]
	Taking the weighted sum proves $c\leq h_\Lambda^{\ba}\leq mc$.
	The Dirac conjugacies give $h_{\Lambda^0}^{\ba}=c$, while Proposition
	\ref{prop:empirical-amplification} gives
	\[
	\Lambda^1=(e_{1,m})_{\push}(\mu^{\otimes m})
	\in\mathscr Q_m(\mu),\qquad h_{\Lambda^1}^{\ba}=mc.
	\]
	Here the omitted arguments of weighted entropies are
	$(G,\Mcal\mathbf X)$.
	
	If $c<\infty$, affinity of entropy gives, for $0\leq t\leq1$,
	\[
	\Lambda_t=(1-t)\Lambda^0+t\Lambda^1\in\mathscr Q_m(\mu),
	\qquad h_{\Lambda_t}^{\ba}(G,\Mcal\mathbf X)
	=(1-t)c+tmc.
	\]
	Thus every value in $[c,mc]$ is attained. If $c=\infty$, the lower bound implies that all the corresponding weighted entropies are infinite.
\end{proof}

\begin{remark}
	\label{rem:Dirac-vs-point-mass}
	For $\mu\in\Mcal_G(X_1)$, the invariant measures
	$(\Delta_1)_{\push}\mu$ and $\delta_\mu$ have the same barycenter
	$\mu$, but their weighted entropies are
	$h_\mu^{\ba}(G,\mathbf X)$ and zero, respectively.
	The latter is supported on $E_m(X_1)$ exactly when
	$\mu\in E_m(X_1)$. Thus, the lower bound in Theorem
	\ref{thm:empirical-barycenter-extrema} holds for a fixed empirical
	tower. Moreover, the interval assertion applies to invariant measures and does
	not guarantee that every intermediate value is realized by ergodic measures.
\end{remark}

\subsection{Weighted pressure and entropy of empirical measure towers}
\label{sec:empirical-pressure}

For $\varphi\in C(X_1)$, its barycentric lift satisfies
\begin{equation}
\int_{\Mcal(X_1)}\widehat\varphi\,d\Lambda
=\int_{X_1}\varphi\,db(\Lambda).
\label{eq:barycentric-energy}
\end{equation}
Thus the potential integral depends only on the barycenter. The
entropy maximum in Theorem \ref{thm:empirical-barycenter-extrema} determines
the pressure on the empirical tower.

\begin{theorem}
\label{thm:empirical-pressure}
For every $m\geq1$ and every $\varphi\in C(X_1)$,
\begin{align}
P^{\ba}(G,\mathbf E_m,\widehat\varphi)
&=mP^{\ba}(G,\mathbf X,\varphi/m),
\label{eq:empirical-pressure}\\
\htop^{\ba}(G,\mathbf E_m)
&=m\htop^{\ba}(G,\mathbf X).
\label{eq:empirical-topological-entropy}
\end{align}
Equivalently,
\[
P^{\ba}(G,\mathbf E_m,m\widehat\varphi)
=mP^{\ba}(G,\mathbf X,\varphi).
\]
These identities hold with infinite values allowed.
\end{theorem}

\begin{proof}
	By the variational principle, \eqref{eq:barycentric-energy}, and Theorem
	\ref{thm:empirical-barycenter-extrema},
	\begin{align*}
		P^{\ba}(G,\mathbf E_m,\widehat\varphi)
		&=\sup_{\mu\in\Mcal_G(X_1)}\sup_{\Lambda\in\mathscr Q_m(\mu)}
		\left\{h_\Lambda^{\ba}(G,\Mcal\mathbf X)+\int\varphi\,d\mu\right\}\\
		&=\sup_{\mu\in\Mcal_G(X_1)}
		\left\{m h_\mu^{\ba}(G,\mathbf X)+\int\varphi\,d\mu\right\}\\
		&=mP^{\ba}(G,\mathbf X,\varphi/m).
	\end{align*}
	Setting $\varphi=0$ yields \eqref{eq:empirical-topological-entropy}, and replacing $\varphi$ by
	$m\varphi$ gives the equivalent pressure identity.
\end{proof}

For a tower of finite weighted topological entropy, an invariant
measure is a {\it weighted equilibrium state} for a continuous potential if it attains the supremum in the weighted variational principle.

\begin{corollary}
\label{cor:empirical-equilibrium}
Assume $\htop^{\ba}(G,\mathbf X)<\infty$. An invariant measure
$\Lambda$ on $E_m(X_1)$ is a weighted equilibrium state for
$(\mathbf E_m,\widehat\varphi)$ if and only if $\mu=b(\Lambda)$
is a weighted equilibrium state for $(\mathbf X,\varphi/m)$ and
\[
h_\Lambda^{\ba}(G,\Mcal\mathbf X)=m h_\mu^{\ba}(G,\mathbf X).
\]
In particular, $(\mathbf E_m,\widehat{\varphi})$ admits a weighted equilibrium state if and only if $(\mathbf X,\varphi/m)$ does. For every equilibrium state $\mu$ of
$(\mathbf X,\varphi/m)$, the measure
$(e_{1,m})_{\push}(\mu^{\otimes m})$ is an equilibrium state of
$(\mathbf E_m,\widehat\varphi)$.
\end{corollary}

\begin{proof}
	Let $\mu=b(\Lambda)$. All terms below are finite, and we have
	\begin{align*}
		h_\Lambda^{\ba}(G,\Mcal\mathbf X)+\int\widehat\varphi\,d\Lambda
		&\leq m h_\mu^{\ba}(G,\mathbf X)+\int\varphi\,d\mu\\
		&\leq mP^{\ba}(G,\mathbf X,\varphi/m)
		=P^{\ba}(G,\mathbf E_m,\widehat\varphi).
	\end{align*}
	Equality holds throughout if and only if the two stated
	conditions hold. The independent empirical measure realizes
	the entropy upper bound by Proposition \ref{prop:empirical-amplification}.
\end{proof}

\begin{proof}[Proof of Theorem \ref{thm:intro-empirical}]
	The assertions follow from Theorems
	\ref{thm:empirical-barycenter-extrema} and \ref{thm:empirical-pressure}.
\end{proof}

\subsection{Relative products and relative empirical towers}
\label{sec:relative-empirical}

For $i<j$, write $\pi_{i,j}=\pi_{j-1}\circ\cdots\circ\pi_i$,
and set $\pi_{j,j}=\id_{X_j}$. We fix $2\leq j\leq k$ and
require all empirical sample points to have the same image in $X_j$.

\begin{definition}
\label{def:relative-empirical-tower}
For $m\geq1$, set
\begin{align*}
E_m^{(j)}(X_1)
&=\{\eta\in E_m(X_1):
\widehat\tau_{j-1}\eta\in\Delta_j(X_j)\},\\
E_m^{(j)}(X_i)&=\widehat\tau_{i-1}(E_m^{(j)}(X_1)),
\qquad 1\leq i\leq k.
\end{align*}
The restricted induced maps define the relative empirical tower
$\mathbf E_m^{(j)}$. For $\mu\in\Mcal_G(X_1)$, put
\[
\mathscr Q_{m,j}(\mu)=
\{\Lambda\in\Mcal_G(E_m^{(j)}(X_1)):b(\Lambda)=\mu\}.
\]
\end{definition}

The fiber product
\[
X_{1,X_j}^m=
\{(x_1,\ldots,x_m):
\tau_{j-1}(x_1)=\cdots=\tau_{j-1}(x_m)\}
\]
is compact and invariant, and its image under $e_{1,m}$ is
$E_m^{(j)}(X_1)$. Hence all spaces in the relative empirical tower
are compact and invariant, and its factor maps are surjective. By the surjectivity of $\tau_{i-1}:X_1\to X_i$, 
for each $i<j$, $E_m^{(j)}(X_i)$ is the image of $X_{i,X_j}^m$ under $e_{i,m}$. 
For $i\geq j$, we have
\begin{equation}
E_m^{(j)}(X_i)=\Delta_i(X_i).
\label{eq:relative-empirical-lower-spaces}
\end{equation}
We retain the notation $D_j^{\ba}(\mu)$ from
\eqref{eq:intro-relative-contribution} and have the following result.

\begin{theorem}
\label{thm:relative-empirical-amplification}
Let $\mu\in\Mcal_G(X_1)$ and disintegrate it over $X_j$ as
$\mu=\int_{X_j}\mu_y^{(j)}\,d\mu_j(y)$. Define
\begin{align*}
\rho_m^{(j)}=\int_{X_j}(\mu_y^{(j)})^{\otimes m}\,d\mu_j(y),
\qquad
\Lambda_m^{(j)}=(e_{1,m})_{\push}\rho_m^{(j)}.
\end{align*}
Then $\Lambda_m^{(j)}\in\mathscr Q_{m,j}(\mu)$. Its image
$\Lambda_{i,m}^{(j)}=(\widehat\tau_{i-1})_{\push}\Lambda_m^{(j)}$
satisfies
\begin{equation}
h_{\Lambda_{i,m}^{(j)}}(G,\Mcal(X_i))=
\begin{cases}
h_{\mu_j}(G,X_j)+m h_{\mu_i}(G,X_i\mid X_j),&i<j,\\
h_{\mu_i}(G,X_i),&i\geq j.
\end{cases}
\label{eq:relative-entropy-profile}
\end{equation}
For $i\geq j$, one has
$\Lambda_{i,m}^{(j)}=(\Delta_i)_{\push}\mu_i$. In particular,
\begin{equation}
h_{\Lambda_m^{(j)}}^{\ba}(G,\Mcal\mathbf X)
=h_\mu^{\ba}(G,\mathbf X)+(m-1)D_j^{\ba}(\mu).
\label{eq:relative-weighted-amplification}
\end{equation}
Moreover, every $\Lambda\in\mathscr Q_{m,j}(\mu)$ satisfies
\begin{equation}
h_\mu^{\ba}(G,\mathbf X)
\leq h_\Lambda^{\ba}(G,\Mcal\mathbf X)
\leq h_\mu^{\ba}(G,\mathbf X)+(m-1)D_j^{\ba}(\mu).
\label{eq:relative-barycenter-extrema}
\end{equation}
Both endpoints are attained, by $(\Delta_1)_{\push}\mu$ and
$\Lambda_m^{(j)}$, respectively. If $h_\mu^{\ba}(G,\mathbf X)$
is finite, all values in this interval are attained. If it is
infinite, every measure in $\mathscr Q_{m,j}(\mu)$ has infinite
weighted entropy.
\end{theorem}

\begin{proof}
	Write $B=h_{\mu_j}(G,X_j)$,
	$H_i=h_{\mu_i}(G,X_i)$, and
	$R_i=h_{\mu_i}(G,X_i\mid X_j)$ for $i<j$.
	By Lemma \ref{lem:relative-product-entropy}, $\rho_m^{(j)}$ is an
	invariant self-joining over $X_j$ with all marginals $\mu$.
	Thus $\Lambda_m^{(j)}$ is invariant and supported on
	$E_m^{(j)}(X_1)$, and
	\[
	\int\psi\,db(\Lambda_m^{(j)})
	=\frac1m\sum_{r=1}^m\int\psi(x_r)\,d\rho_m^{(j)}
	=\int\psi\,d\mu.
	\]
	For $i<j$, the conditional measures
	$\mu_{i,y}^{(j)}=(\tau_{i-1})_{\push}\mu_y^{(j)}$ disintegrate
	$\mu_i$ over $\mu_j$, and
	\[
	\rho_{i,m}^{(j)}
	=(\tau_{i-1}^{\times m})_{\push}\rho_m^{(j)}
	=\int_{X_j}(\mu_{i,y}^{(j)})^{\otimes m}\,d\mu_j(y).
	\]
	By Lemma \ref{lem:relative-product-entropy}, \eqref{eq:relative-addition}, and Lemma \ref{lem:finite-fiber-entropy}, we obtain
	\[
	h_{\Lambda_{i,m}^{(j)}}(G,\Mcal(X_i))
	=h_{\rho_{i,m}^{(j)}}(G,X_{i,X_j}^m)=B+mR_i.
	\]
	For $i\geq j$, all sample coordinates coincide after projection,
	so $\Lambda_{i,m}^{(j)}=(\Delta_i)_{\push}\mu_i$.
	This proves \eqref{eq:relative-entropy-profile}.
	Since $H_i=B+R_i$ for $i<j$, weighted summation yields
	\begin{align*}
		h_{\Lambda_m^{(j)}}^{\ba}(G,\Mcal\mathbf X)
		&=\sum_{i<j}a_i(B+mR_i)+\sum_{i\geq j}a_iH_i\\
		&=h_\mu^{\ba}(G,\mathbf X)+(m-1)D_j^{\ba}(\mu).
	\end{align*}
	Here we only take sums of nonnegative terms, with the convention $0\cdot\infty=0$.
	
	Now let $\Lambda\in\mathscr Q_{m,j}(\mu)$ and let $\rho$ be its
	symmetric lift. The identity
	\[
	e_{1,m}^{-1}(E_m^{(j)}(X_1))=X_{1,X_j}^m
	\]
	shows that $\rho$ is a self-joining over $X_j$.
	For $i<j$, its image $\rho_i$ has marginals $\mu_i$, and hence
	\[
	h_{\Lambda_i}(G,\Mcal(X_i))
	=h_{\rho_i}(G,X_{i,X_j}^m)\leq B+mR_i.
	\]
	For $i\geq j$, its Dirac support and
	\eqref{eq:barycenter-factor-compatibility} imply
	$\Lambda_i=(\Delta_i)_{\push}\mu_i$.
	The upper bound follows by weighted summation; the lower bound
	follows from $\mathscr Q_{m,j}(\mu)\subset\mathscr Q_m(\mu)$
	and Theorem \ref{thm:empirical-barycenter-extrema}.
	The Dirac measure and $\Lambda_m^{(j)}$ attain the endpoints.
	
	If $c=h_\mu^{\ba}(G,\mathbf X)<\infty$, then
	$D_j^{\ba}(\mu)\leq c$, and affinity gives
	\[
	h_{(1-t)(\Delta_1)_{\push}\mu+t\Lambda_m^{(j)}}^{\ba}
	(G,\Mcal\mathbf X)=c+t(m-1)D_j^{\ba}(\mu),\quad 0\leq t\leq1.
	\]
	These measures have the prescribed support and barycenter.
	If $c=\infty$, the lower bound finishes the proof.
\end{proof}

\begin{corollary}
\label{cor:relative-empirical-pressure}
For every $m\geq1$, $2\leq j\leq k$, and $\varphi\in C(X_1)$,
\begin{equation}
\begin{split}
P^{\ba}(G,\mathbf E_m^{(j)},\widehat\varphi)
=\sup_{\mu\in\Mcal_G(X_1)}
\biggl\{&h_\mu^{\ba}(G,\mathbf X)+(m-1)D_j^{\ba}(\mu)\\
&+\int_{X_1}\varphi\,d\mu\biggr\}.
\end{split}
\label{eq:relative-empirical-pressure}
\end{equation}
In particular,
\[
\htop^{\ba}(G,\mathbf E_m^{(j)})
=\sup_{\mu\in\Mcal_G(X_1)}
\{h_\mu^{\ba}(G,\mathbf X)+(m-1)D_j^{\ba}(\mu)\}.
\]
\end{corollary}

\begin{proof}
	The variational principle and \eqref{eq:barycentric-energy} give
	\begin{align*}
		P^{\ba}(G,\mathbf E_m^{(j)},\widehat\varphi)
		&=\sup_{\mu\in\Mcal_G(X_1)}
		\sup_{\Lambda\in\mathscr Q_{m,j}(\mu)}
		\left\{h_\Lambda^{\ba}(G,\Mcal\mathbf X)+\int\varphi\,d\mu\right\}\\
		&=\sup_{\mu\in\Mcal_G(X_1)}
		\left\{h_\mu^{\ba}(G,\mathbf X)+(m-1)D_j^{\ba}(\mu)
		+\int\varphi\,d\mu\right\},
	\end{align*}
	where the second equality follows from Theorem
	\ref{thm:relative-empirical-amplification}.
	Setting $\varphi=0$ yields the corresponding entropy result.
\end{proof}

\begin{remark}
	\label{rem:successive-relative-entropies}
	Suppose $h _\mu^{\ba}(G,\mathbf  X)<\infty$, and put
	$r _\ell (\mu)=h _{\mu _\ell}(G,X _\ell\mid  X _{\ell+1})$.
	The addition formula gives
	\[
	h _\mu^{\ba}(G,\mathbf X)
	=A _kh _{\mu _k}(G,X _k)+\sum _{\ell<k}A _\ell  r _\ell (\mu),
	\qquad D _j^{\ba}(\mu)=\sum _{\ell<j}A _\ell  r _\ell (\mu).
	\]
	For the induced measures in Theorem
	\ref{thm:relative-empirical-amplification},
	\[
	r _\ell (\Lambda _m^{(j)})=
	\begin{cases}m  r _\ell (\mu),&\ell<j,\\
		r _\ell (\mu),&\ell\geq  j .
	\end{cases}
	\]
	Here $r _\ell (\Lambda _m^{(j)})$  denotes the condition entropy of  induced level $\ell$ relative to  level $\ell+1$. The level-$j$
	distribution is $(\Delta _j)_{\push}\mu _j$.
	
	For finite level entropies, the  expression
	$h _\mu^{\ba}+(m-1)D _j^{\ba}(\mu)$ has coefficients
	$ma _i$ for $i<j$, $a _j-(m-1)A _{j-1}$ at $i=j$, and $a _i$ for $i>j$. Since the coefficient at  $j$ may be negative,
	\eqref{eq:relative-empirical-pressure} is more naturally expressed in terms of conditional entropies; it need not represent a weighted pressure with nonnegative weights as in Definition \ref{def:weighted-pressure}.
\end{remark}


\begin{proof}[Proof of Theorem \ref{thm:intro-relative}]
	Apply Theorem \ref{thm:relative-empirical-amplification} and Corollary
	\ref{cor:relative-empirical-pressure}.
\end{proof}

\subsection{Weighted entropy of the induced tower}
\label{sec:entropy}
The following lemma compares the weighted topological entropy of a tower
with the ordinary topological entropy of its first system. In particular,
under the assumption $a_1>0$, these two entropies vanish simultaneously.

\begin{lemma}
\label{lem:entropy-comparison}
Let $A=\sum_{i=1}^k a_i$.  Then
\begin{equation}
  a_1\htop(G,X_1)
  \leq h_{\mathrm{top}}^{\ba}(G,\mathbf X)
  \leq A\htop(G,X_1).
  \label{eq:original-entropy-comparison}
\end{equation}
The induced tower satisfies
\begin{equation}
  a_1\htop(G,\Mcal(X_1))
  \leq h_{\mathrm{top}}^{\ba}(G,\Mcal\mathbf X)
  \leq A\htop(G,\Mcal(X_1)).
  \label{eq:induced-entropy-comparison}
\end{equation}
\end{lemma}

\begin{proof}
	For every $\mu\in\Mcal_G(X_1)$, the monotonicity of entropy under factor maps gives
	\[
	a_1h_\mu(G,X_1)
	\leq\sum_{i=1}^ka_i h_{\mu_i}(G,X_i)
	\leq A h_\mu(G,X_1).
	\]
	Taking the supremum over $\mu\in \Mcal_G(X_1)$ and applying the ordinary and weighted variational
	principles yields \eqref{eq:original-entropy-comparison}. Applying the same argument to $\Mcal\mathbf X$ proves \eqref{eq:induced-entropy-comparison}.
\end{proof}

We now prove the dichotomy result for weighted entropy.

\begin{proof}[Proof of Theorem \ref{thm:intro-entropy}]
	If $\htop^{\ba}(G,\mathbf X)=0$, then Lemma
	\ref{lem:entropy-comparison} and Proposition \ref{prop:ordinary-induced-dichotomy} imply
	\[
	\htop(G,X_1)=\htop(G,\Mcal(X_1))=0,
	\qquad \htop^{\ba}(G,\Mcal\mathbf X)=0.
	\]
	If $\htop^{\ba}(G,\mathbf X)>0$, the variational principle and Theorem
	\ref{thm:empirical-pressure} give, for every $m\geq1$,
	\[
	\htop^{\ba}(G,\Mcal\mathbf X)
	\geq\htop^{\ba}(G,\mathbf E_m)
	=m\htop^{\ba}(G,\mathbf X).
	\]
	Letting $m\to \infty$, we obtain $\htop^{\ba}(G,\Mcal \mathbf X)=+\infty$.
\end{proof}

\subsection{Weighted pressure of the induced tower}
\label{sec:pressure}

For barycentric potentials, the Dirac embeddings preserve both the
weighted measure-theoretic entropy and the integral of the potential.
The weighted variational principle therefore gives the following
comparison between the weighted pressures of the original and induced towers.
\begin{proposition}
\label{prop:pressure-comparison}
For every $\varphi\in C(X_1)$,
\begin{equation}
  P^{\ba}(G,\Mcal\mathbf X,\widehat\varphi)
  \geq P^{\ba}(G,\mathbf X,\varphi).
  \label{eq:pressure-comparison}
\end{equation}
\end{proposition}

\begin{proof}
	For $\mu\in\Mcal_G(X_1)$, let $\Lambda=(\Delta_1)_{\push}\mu$.
	The Dirac conjugacies and \eqref{eq:barycentric-energy} give
	\[
	h_\Lambda^{\ba}(G,\Mcal\mathbf X)=h_\mu^{\ba}(G,\mathbf X),
	\qquad \int\widehat\varphi\,d\Lambda=\int\varphi\,d\mu.
	\]
	Inserting these measures into the induced variational principle \eqref{eq:induced-pressure-VP} and
	taking the supremum over $\mu\in \Mcal_G(X_1)$ completes the proof.
\end{proof}

Restricting to the empirical towers gives the following bounds
for arbitrary continuous potentials and for barycentric potentials.

\begin{corollary}
\label{cor:pressure-amplification}
For every $\Phi\in C(\Mcal(X_1))$ and every $m\geq1$,
\begin{equation}
P^{\ba}(G,\Mcal\mathbf X,\Phi)
\geq m\htop^{\ba}(G,\mathbf X)+\min\Phi.
\label{eq:arbitrary-potential-amplification}
\end{equation}
For every $\varphi\in C(X_1)$,
\begin{align*}
P^{\ba}(G,\Mcal\mathbf X,\widehat\varphi)
\geq mP^{\ba}(G,\mathbf X,\varphi/m).
\end{align*}
\end{corollary}

\begin{proof}
	Restriction to the compact invariant tower $\mathbf E_m$ gives
	\begin{align*}
		P^{\ba}(G,\Mcal\mathbf X,\Phi)
		&\geq P^{\ba}(G,\mathbf E_m,\Phi|_{E_m(X_1)})\\
		&\geq\htop^{\ba}(G,\mathbf E_m)+\min\Phi
		=m\htop^{\ba}(G,\mathbf X)+\min\Phi.
	\end{align*}
	For a barycentric potential, the same restriction and
	\eqref{eq:empirical-pressure} give
	\[
	P^{\ba}(G,\Mcal\mathbf X,\widehat\varphi)
	\geq mP^{\ba}(G,\mathbf X,\varphi/m).
	\]
\end{proof}

The weighted entropy dichotomy and Corollary \ref{cor:pressure-amplification}
yield the following classification of induced weighted pressure.

\begin{theorem}
\label{thm:weighted-pressure-classification}
Let $\Phi\in C(\Mcal(X_1))$.
\begin{enumerate}
  \item If $h_{\mathrm{top}}^{\ba}(G,\mathbf X)>0$, then
  \begin{equation}
    P^{\ba}(G,\Mcal\mathbf X,\Phi)=+\infty.
    \label{eq:positive-entropy-pressure}
  \end{equation}
  \item If $h_{\mathrm{top}}^{\ba}(G,\mathbf X)=0$, then
  \begin{equation}
    P^{\ba}(G,\Mcal\mathbf X,\Phi)
    =\max_{\Lambda\in\Mcal_G(\Mcal(X_1))}
       \int_{\Mcal(X_1)}\Phi\,d\Lambda<+\infty.
    \label{eq:zero-entropy-pressure}
  \end{equation}
  \item For every $\varphi\in C(X_1)$,
  \begin{equation}
    P^{\ba}(G,\Mcal\mathbf X,\widehat\varphi)
    =
    \begin{cases}
      P^{\ba}(G,\mathbf X,\varphi)
      =\displaystyle\max_{\mu\in\Mcal_G(X_1)}
        \int_{X_1}\varphi\,d\mu,
        &h_{\mathrm{top}}^{\ba}(G,\mathbf X)=0,\\[4mm]
      +\infty,
        &h_{\mathrm{top}}^{\ba}(G,\mathbf X)>0.
    \end{cases}
    \label{eq:barycentric-pressure-classification}
  \end{equation}
\end{enumerate}
\end{theorem}

\begin{proof}
	If $\htop^{\ba}(G,\mathbf X)>0$, then for every $m\geq1$,
	\[
	P^{\ba}(G,\Mcal\mathbf X,\Phi)
	\geq m\htop^{\ba}(G,\mathbf X)+\min\Phi.
	\]
	Letting $m\to\infty$ proves \textup{(i)}.
	
	Suppose $\htop^{\ba}(G,\mathbf X)=0$.
	By Theorem \ref{thm:intro-entropy} and the variational
	principle, every invariant measure on either tower has zero
	weighted entropy. Hence
	\[
	P^{\ba}(G,\Mcal\mathbf X,\Phi)
	=\sup_{\Lambda\in\Mcal_G(\Mcal(X_1))}\int\Phi\,d\Lambda.
	\]
	The supremum is finite and attained because the invariant
	measure space is nonempty and compact and the integral is
	continuous. This proves \textup{(ii)}.
	
	For a barycentric potential, invariance of barycenters and
	$b(\delta_\mu)=\mu$ for $\mu\in\Mcal_G(X_1)$ give
	\[
	\max_{\Lambda\in\Mcal_G(\Mcal(X_1))}\int\widehat\varphi\,d\Lambda
	=\max_{\mu\in\Mcal_G(X_1)}\int\varphi\,d\mu
	=P^{\ba}(G,\mathbf X,\varphi).
	\]
	Together with \textup{(i)}, this proves \textup{(iii)}.
\end{proof}

\begin{proof}[Proof of Theorem \ref{thm:intro-pressure}]
	Combine Proposition \ref{prop:pressure-comparison} with Theorem
	\ref{thm:weighted-pressure-classification}.
\end{proof}

\begin{remark}
The zero--infinity dichotomy for induced weighted entropy does not
extend to weighted pressure. Indeed, when $h_{\mathrm{top}}^{\ba}(G,\mathbf X)=0$,
it follows from \eqref{eq:zero-entropy-pressure} that a constant potential $\Phi\equiv c$ has induced weighted pressure $P^{\ba}(G,\Mcal\mathbf X,c)=c$ for every $c\in\R$, whereas when
$h_{\mathrm{top}}^{\ba}(G,\mathbf X)>0$, the induced weighted pressure
is infinity for every $\Phi\in C(\Mcal(X_1))$.
\end{remark}

\section{$\Z$-actions and weighted entropy of subsets}
\label{sec:consequences}

In this section, we first identify the full-space Feng--Huang weighted entropy and pressure with the invariants of the corresponding $\Z$-tower and apply the results of the preceding section to the empirical and induced towers. After presenting two examples to illustrate these formulas, we turn to the study of subsets. Specifically, for a single factor map, the covering weighted entropy satisfies both the empirical formula and the induced dichotomy for every nonempty subset. Moreover, for the Feng--Huang weighted entropy on finite factor towers, both conclusions hold for compact invariant subsets. Finally, we conclude this section by computing these two weighted entropies for the same compact noninvariant subset in an alternating-block example, which shows that zero Feng--Huang weighted entropy need not be preserved by induced tower.

\subsection{Definitions and full-space identification}

Throughout this section, let
\begin{equation}
    \mathbf X:\ 
    (X_1,T_1)\xrightarrow{\pi_1}(X_2,T_2)
    \xrightarrow{\pi_2}\cdots
    \xrightarrow{\pi_{k-1}}(X_k,T_k)
    \label{eq:discrete-tower}
\end{equation}
be a finite factor tower of compact metrizable systems, with each $T_i$
a homeomorphism. Fix compatible metrics $d_i$ and an admissible weight
vector $\ba=(a_1,\ldots,a_k)$, where $a_1>0$ and $a_i\geq0$ for $i\geq2$.
As before, write $\tau_0=\id_{X_1}$,
$\tau_{i-1}=\pi_{i-1}\circ\cdots\circ\pi_1$ for $i\geq2$, and put
$$
A_i=\sum_{j=1}^i a_j,
\quad A=A_k.
$$
The following definition is due to Feng and Huang
\cite[Definitions~1.2--1.3]{FengHuang2016}.

\begin{definition}
    \label{def:FH-subset}
    For $x\in X_1$, $n\in\N$ and $\eps>0$, define
    \begin{align}
        B_n^{\ba}(x,\eps)=\{y\in X_1:
        &\ d_i(T_i^j\tau_{i-1}x,T_i^j\tau_{i-1}y)<\eps,
        \notag\\[-1mm]
        &\ 0\leq j<\lceil A_i n\rceil,\  1\leq i\leq k\}.
        \label{eq:FH-subset-ball}
    \end{align}
    For a nonempty subset $Z\subset X_1$, $s\geq0$ and $N\in\N$, let
    \begin{equation}\label{eq:FH-subset-content}
        \mathscr C_{N,\eps}^{\ba,s}(T_1,Z)
        =\inf\left\{\sum_\ell e^{-sn_\ell}:
        Z\subset\bigcup_\ell B_{n_\ell}^{\ba}(x_\ell,\eps),\ x_\ell \in X_1,\  
        n_\ell\geq N\right\}.
    \end{equation}
    Set $\mathscr C_{\eps}^{\ba,s} (T_1,Z)=\lim_{N\to\infty}\mathscr C_{N,\eps}^{\ba,s}(T_1,Z)$.
    Its critical exponent is denoted by $\hFH^{\ba}(T_1,Z,\eps)$, so that
    \begin{align*}
        \mathscr C_{\eps}^{\ba,s}(T_1,Z)=
        \begin{cases}
            +\infty,&s<\hFH^{\ba}(T_1,Z,\eps),\\
            0,&s>\hFH^{\ba}(T_1,Z,\eps).
        \end{cases}
    \end{align*}
    The {\it $\ba$-weighted topological entropy} of $Z$ is defined by
    $$
    \hFH^{\ba}(T_1,Z)=\lim_{\eps\downarrow0}\hFH^{\ba}(T_1,Z,\eps).
    $$
\end{definition}

The value of $\hFH^{\ba}(T_1,Z)$ is independent of the compatible metrics.
For the full space, we write
$$
\hFH^{\ba}(T_1)=\hFH^{\ba}(T_1,X_1).
$$
For $\varphi\in C(X_1)$, let
$P_{\mathrm{FH}}^{\ba}(T_1,\varphi)$ denote the $\ba$-weighted topological
pressure of Feng and Huang \cite[Definitions~3.1--3.2]{FengHuang2016}, with the potential normalized so that its integral has coefficient $1$ in the variational formula. 
In particular,
$P_{\mathrm{FH}}^{\ba}(T_1,0)=\hFH^{\ba}(T_1)$.

For a factor map between two systems, Tsukamoto
\cite[Corollary~1.4]{Tsukamoto2023} identified the Feng--Huang weighted
entropy with the weighted entropy given by his recursive covering definition.
The identification follows by comparing their variational principles.
Alibabaei extended the recursive construction and this identification
to arbitrary finite factor towers
\cite[Corollary~1.3 and Theorem~2.1]{Alibabaei2025}.
To express these equalities in the present notation, regard
\eqref{eq:discrete-tower} as a $\Z$-tower with F\o lner sets
$\{0,1,\ldots,n-1\}$. Feng and Huang's variational principle
\cite[Theorem~1.4 and Corollary~1.5]{FengHuang2016} gives
$$
P_{\mathrm{FH}}^{\ba}(T_1,\varphi)
=\sup_{\mu\in\Mcal(X_1,T_1)}
\left\{h_\mu^{\ba}(\Z,\mathbf X)
+\int_{X_1}\varphi\,d\mu\right\}.
$$
Comparing this formula with \eqref{eq:weighted-pressure-VP}, using
the weight conversion \eqref{eq:weight-conversion} and the normalization
\eqref{eq:weighted-pressure-definition}, yields
\begin{equation}
    \begin{aligned}
        \hFH^{\ba}(T_1)
        &=h_{\mathrm{top}}^{\ba}(\Z,\mathbf X),\\
        P_{\mathrm{FH}}^{\ba}(T_1,\varphi)
        &=P^{\ba}(\Z,\mathbf X,\varphi).
    \end{aligned}
    \label{eq:FH-full-space-identification}
\end{equation}
Here $\Mcal(X_1,T_1)$ denotes the set of $T_1$-invariant Borel
probability measures. 

The same argument applies to the induced tower. Writing
$T_{i\push}=(T_i)_{\push}$, we obtain, for every
$\Phi\in C(\Mcal(X_1))$,
\begin{equation}
    \begin{aligned}
        \hFH^{\ba}(T_{1\push})
        &=h_{\mathrm{top}}^{\ba}(\Z,\Mcal\mathbf X),\\
        P_{\mathrm{FH}}^{\ba}(T_{1\push},\Phi)
        &=P^{\ba}(\Z,\Mcal\mathbf X,\Phi).
    \end{aligned}
    \label{eq:FH-induced-full-space-identification}
\end{equation}
The notation on the left refers to the corresponding weighted entropy and pressure for the induced factor tower.

For a tower with a single factor map, we shall also use the covering
definition of subset weighted entropy in \cite[{\S}1.1, (1.3)]{Tsukamoto2026Comparison}.
We use the normalization of Definition \ref{def:weighted-pressure}.

\begin{definition}
	\label{def:two-step-subset}
	Suppose that $k=2$. Write $A=a_1+a_2$ and $\theta=a_1/A$, so that
	$0<\theta\leq1$. For $i=1,2$, write
	\[
	d_{i,n}(x,y)=\max_{0\leq t<n}d_i(T_i^t x,T_i^t y).
	\]
	For $B\subset X_i$, let $N_{i,n}(B,\eps)$ be the least number of
	open subsets of $X_i$ of $d_{i,n}$-diameter less than $\eps$ needed
	to cover $B$, with $N_{i,n}(\varnothing,\eps)=0$. For nonempty
	$Z\subset X_1$, put
	\begin{equation}
		Q_n(Z,\eps)=\inf_{\mathcal V}\sum_{V\in\mathcal V}
		N_{1,n}(Z\cap\pi_1^{-1}V,\eps)^\theta ,
		\label{eq:two-step-subset-count}
	\end{equation}
	where $\mathcal V$ ranges over finite open covers of $\pi_1(Z)$ by
	subsets of $X_2$ of $d_{2,n}$-diameter less than $\eps$. The {\it covering
	$\ba$-weighted topological entropy} of $Z$ is
	\begin{equation}
		\htop^{\ba}(T_1,Z)
		= A\lim_{\eps\downarrow0}\limsup_{n\to\infty}
		\frac1n\log Q_n(Z,\eps).
		\label{eq:two-step-subset-entropy}
	\end{equation}
\end{definition}

Both covers in \eqref{eq:two-step-subset-count} use the same length
$n$. The inner cover is restricted to $Z\cap\pi_1^{-1}V$.
When $Z=X_1$, the infimum is the two-level recursive covering number
at zero potential; the factor $A$ in \eqref{eq:two-step-subset-entropy}
gives precisely $\htop^{\ba}(\Z,\mathbf X)$.
Uniform equivalence of compatible metrics on each $X_i$ shows that
\eqref{eq:two-step-subset-entropy} is independent of the metrics.
We use the same definition on the induced and empirical towers with
the corresponding factor maps.

\subsection{Empirical towers and induced towers}

Applying \eqref{eq:FH-full-space-identification} to the empirical
and relative empirical towers, and using Theorem
\ref{thm:empirical-pressure} and Corollary \ref{cor:relative-empirical-pressure},
we obtain the following Feng--Huang entropy and pressure formulas.

\begin{corollary}
\label{cor:FH-empirical}
Let $S_{i,m}=T_{i\push}|_{E_m(X_i)}$, with the restricted factor
maps. Then, for every $m\geq1$ and $\varphi\in C(X_1)$,
\begin{align*}
\hFH^{\ba}(T_{1\push},E_m(X_1))
&=m\hFH^{\ba}(T_1),
\\
P_{\mathrm{FH}}^{\ba}(S_{1,m},\widehat\varphi)
&=mP_{\mathrm{FH}}^{\ba}(T_1,\varphi/m).
\end{align*}
For $2\leq j\leq k$, let
$S_{i,m}^{(j)}=T_{i\push}|_{E_m^{(j)}(X_i)}$. Then
\begin{equation}
\begin{split}
P_{\mathrm{FH}}^{\ba}(S_{1,m}^{(j)},\widehat\varphi)
=\sup_{\mu\in\Mcal_{\Z}(X_1)}
\biggl\{&h_\mu^{\ba}(\Z,\mathbf X)+(m-1)D_j^{\ba}(\mu)\\
&+\int_{X_1}\varphi\,d\mu\biggr\}.
\end{split}
\label{eq:FH-relative-empirical-pressure}
\end{equation}
Setting $\varphi=0$ in
\eqref{eq:FH-relative-empirical-pressure} gives
$\hFH^{\ba}(T_{1\push},E_m^{(j)}(X_1))$.
\end{corollary}

\begin{proof}
	For the empirical tower, we have
	\begin{align*}
		P_{\mathrm{FH}}^{\ba}(S_{1,m},\widehat\varphi)
		=P^{\ba}(\Z,\mathbf E_m,\widehat\varphi)
		=mP^{\ba}(\Z,\mathbf X,\varphi/m)
		=mP_{\mathrm{FH}}^{\ba}(T_1,\varphi/m).
	\end{align*}
	Similarly, $
	P_{\mathrm{FH}}^{\ba}(S_{1,m}^{(j)},\widehat\varphi)
	=P^{\ba}(\Z,\mathbf E_m^{(j)},\widehat\varphi)$,
	so Corollary \ref{cor:relative-empirical-pressure} gives
	\eqref{eq:FH-relative-empirical-pressure}.
	
	It remains to identify the restricted full-space weighted entropies with the corresponding subset weighted entropies.
	Let $Y$ be either $E_m(X_1)$ or $E_m^{(j)}(X_1)$, with its
	associated restricted factor tower.
	For every weighted Bowen ball meeting $Y$, choose
	$\zeta\in\widehat B_n^{\ba}(\eta,\eps)\cap Y$. Then
	\[
	\widehat B_n^{\ba}(\eta,\eps)\cap Y
	\subset
	\widehat B_n^{\ba}(\zeta,2\eps)\cap Y.
	\]
	Thus $
	\hFH^{\ba}(T_{1\push},Y)
	=\hFH^{\ba}(T_{1\push}|_Y)$.
	Taking $\varphi=0$ in the pressure identities therefore proves the entropy assertions.
\end{proof}

For the induced tower, the same identifications give the
following dichotomy.
\begin{corollary}
    \label{cor:discrete-time}
    For the tower \eqref{eq:discrete-tower},
    $$
    \hFH^{\ba}(T_{1\push})
    =
    \begin{cases}
        0,&\hFH^{\ba}(T_1)=0,\\
        +\infty,&\hFH^{\ba}(T_1)>0.
    \end{cases}
    $$
\end{corollary}

\begin{proof}
    Apply Theorem \ref{thm:intro-entropy} with $G=\Z$ and use
    \eqref{eq:FH-full-space-identification} and
    \eqref{eq:FH-induced-full-space-identification}.
\end{proof}

The pressure classification likewise applies to the Feng--Huang weighted pressure of the induced tower.

\begin{corollary}
    \label{cor:FH-pressure}
    For every $\Phi\in C(\Mcal(X_1))$,
    \begin{equation}
        P_{\mathrm{FH}}^{\ba}(T_{1\push},\Phi)
        =
        \begin{cases}
            \displaystyle\max_{\Lambda\in\Mcal_{\Z}(\Mcal(X_1))}
            \int_{\Mcal(X_1)}\Phi\,d\Lambda,
            &\hFH^{\ba}(T_1)=0,\\[4mm]
            +\infty,&\hFH^{\ba}(T_1)>0.
        \end{cases}
        \label{eq:FH-pressure-classification}
    \end{equation}
    In the zero-entropy case, the maximum is finite and attained. Moreover,
    for every $\varphi\in C(X_1)$ and its barycentric lift
    $\widehat\varphi(\eta)=\int_{X_1}\varphi\,d\eta$, the finite value in
    \eqref{eq:FH-pressure-classification} is given by
    $$
    P_{\mathrm{FH}}^{\ba}(T_{1\push},\widehat\varphi)
    =P_{\mathrm{FH}}^{\ba}(T_1,\varphi)
    =\max_{\mu\in\Mcal_{\Z}(X_1)}\int_{X_1}\varphi\,d\mu.
    $$
\end{corollary}

\begin{proof}
    Use \eqref{eq:FH-full-space-identification} and
    \eqref{eq:FH-induced-full-space-identification} in Theorem
    \ref{thm:weighted-pressure-classification} with $G=\Z$.
\end{proof}

To illustrate the preceding results, we give two examples in which
the weighted entropy and pressure can be computed explicitly.
\begin{example}
	\label{ex:relative-empirical-shifts}
Let $\mathcal A,\mathcal B,\mathcal C$ be finite alphabets with cardinalities $p,q,r\geq2$, respectively. Consider the tower
\[
	X_1=\mathcal A^{\Z}\times\mathcal B^{\Z}\times\mathcal C^{\Z}
	\xrightarrow{\pi_1}
	X_2=\mathcal B^{\Z}\times\mathcal C^{\Z}
	\xrightarrow{\pi_2}
	X_3=\mathcal C^{\Z},
\]
where each $T_i$ is the product of the corresponding two-sided shifts,	and
\[
	\pi_1(u,v,w)=(v,w),\qquad \pi_2(v,w)=w.
\]
For $\ba=(a_1,a_2,a_3)$ with $a_1>0$ and $a_2,a_3\geq0$, put
\[
	A_2=a_1+a_2,\qquad A_3=a_1+a_2+a_3,\qquad
	c_0=a_1\log p+A_2\log q+A_3\log r.
\]
	
For $\nu\in\Mcal_{\Z}(X_1)$, write
\[
	r_1(\nu)=h_\nu(\Z,X_1\mid X_2),\quad
	r_2(\nu)=h_{\nu_2}(\Z,X_2\mid X_3),\quad
	s(\nu)=h_{\nu_3}(\Z,X_3).
\]
Counting length-$n$ names in the respective alphabets gives
\[
	r_1(\nu)\leq\log p,\qquad
	r_2(\nu)\leq\log q,\qquad s(\nu)\leq\log r.
\]
The entropy addition formula yields
\begin{align*}
	h_\nu^{\ba}(\Z,\mathbf X)
	&=a_1r_1(\nu)+A_2r_2(\nu)+A_3s(\nu),\\
	D_2^{\ba}(\nu)&=a_1r_1(\nu),\\
	D_3^{\ba}(\nu)&=a_1r_1(\nu)+A_2r_2(\nu).
\end{align*}
Let $\beta_{\mathcal A},\beta_{\mathcal B},\beta_{\mathcal C}$ be the uniform Bernoulli measures on these three full shifts. Then the product measure
$\mu=\beta_{\mathcal A}\otimes\beta_{\mathcal B}\otimes\beta_{\mathcal C}$
satisfies $r_1(\mu)=\log p$, $ r_2(\mu)=\log q$, and $s(\mu)=\log r$. 
Thus the weighted variational principle gives
$\htop^{\ba}(\Z,\mathbf X)=c_0$.
	
In $E_m^{(2)}(X_1)$, the sample points share their $\mathcal B^{\Z}$ and $\mathcal C^{\Z}$ coordinates, whereas in
$E_m^{(3)}(X_1)$ only the $\mathcal C^{\Z}$ coordinate is required to be common. By Theorem \ref{thm:empirical-pressure} and Corollary
\ref{cor:relative-empirical-pressure} with zero potential, one has
\begin{align*}
	\htop^{\ba}(\Z,\mathbf E_m)&=mc_0,\\
	\htop^{\ba}(\Z,\mathbf E_m^{(2)})
	&=ma_1\log p+A_2\log q+A_3\log r,\\
	\htop^{\ba}(\Z,\mathbf E_m^{(3)})
	&=ma_1\log p+mA_2\log q+A_3\log r.
\end{align*}
Indeed, the preceding bounds give the upper estimates in the two relative formulas, and $\mu$ attains both suprema. These values also
give the corresponding Feng--Huang weighted entropies by \eqref{eq:FH-full-space-identification} and
Corollary \ref{cor:FH-empirical}. Since $c_0>0$,
Corollary \ref{cor:discrete-time} further gives $
\hFH^{\ba}(T_{1\push})=+\infty.
$
\end{example}

\begin{example}
Let $X_i=[0,1]$, let $T_i=\id_{[0,1]}$ for $1\leq i\leq k$, and let $\pi_i=\id_{[0,1]}$ for $1\leq i<k$.
Every transformation in the original, empirical, and full induced towers is the identity, so all their weighted entropies vanish. Set
\[
	\varphi(x)=x,\qquad
	\widehat\varphi(\eta)=\int_{[0,1]}x\,d\eta(x).
\]
The lifted potential is nonconstant, since $\widehat\varphi(\delta_0)=0$ and
$\widehat\varphi(\delta_1)=1$. By Corollary \ref{cor:FH-pressure},
\begin{align*}
	P_{\mathrm{FH}}^{\ba}(T_{1\push},\widehat\varphi)
	=P_{\mathrm{FH}}^{\ba}(T_1,\varphi)
	=\max_{\mu\in\Mcal([0,1])}\int_{[0,1]}x\,d\mu(x)=1.
\end{align*}
The induced maximum is attained by the invariant measure $\delta_{\delta_1}$ on $\Mcal([0,1])$. Writing $S_{i,m}=T_{i\push}|_{E_m(X_i)}$, we also have $P_{\mathrm{FH}}^{\ba}(S_{1,m},\widehat\varphi) =mP_{\mathrm{FH}}^{\ba}(T_1,\varphi/m)=1$
by Corollary \ref{cor:FH-empirical}.
	
More generally, for each $c\in\R$, the nonconstant potential $\varphi_c(x)=x+c-1$ satisfies
\[
	P_{\mathrm{FH}}^{\ba}(T_{1\push},\widehat\varphi_c)=c.
\]
Thus a fixed tower of zero weighted entropy admits nonconstant barycentric potentials with any prescribed finite induced weighted
pressure.
\end{example}

\subsection{Covering weighted entropy of subsets}
\label{sec:covering-subsets}

Throughout this subsection $k=2$, $A=a_1+a_2$ and $\theta=a_1/A$.
For every nonempty $Z\subset X_1$, set
\begin{equation}
	\Mcal(Z)=\{\eta\in\Mcal(X_1):\supp\eta\subset Z\},
	\qquad E_m(Z)=e_{1,m}(Z^m).
	\label{eq:supported-measure-subset}
\end{equation}
These sets are considered in the induced and empirical
towers, respectively. If $Z$ is compact, the support condition is equivalent to
$\eta(Z)=1$.

We first compare \eqref{eq:two-step-subset-entropy} with ordinary
upper capacity entropy, for which we use the notation
\[
\htop^{\mathrm{UC}}(T_i,Z)
=\lim_{\eps\downarrow0}\limsup_{n\to\infty}
\frac1n\log N_{i,n}(Z,\eps),\qquad \varnothing\ne Z\subset X_i .
\]

\begin{lemma}\label{lem:covering-capacity-comparison}
For every nonempty $Z\subset X_1$, 
\[
a_1\htop^{\mathrm{UC}}(T_1,Z)
\leq \htop^{\ba}(T_1,Z)
\leq a_1\htop^{\mathrm{UC}}(T_1,Z)
+A\htop^{\mathrm{UC}}(T_2,\pi_1 Z).
\]
In particular, $\htop^{\ba}(T_1,Z)$ is zero, positive, or infinite if and only if $\htop^{\mathrm{UC}}(T_1,Z)$ has the corresponding property. The same assertions hold for the induced tower.
\end{lemma}

\begin{proof}
	For a cover $\mathcal V$ in \eqref{eq:two-step-subset-count}, put
	$t_V=N_{1,n}(Z\cap\pi_1^{-1}V,\eps)$. Since $\{Z\cap\pi_1^{-1}V\}_{V\in \mathcal{V}}$ 
	covers $Z$, we have
	\[
	N_{1,n}(Z,\eps)^\theta\leq
	\Bigl(\sum_{V\in\mathcal V}t_V\Bigr)^\theta
	\leq\sum_{V\in\mathcal V}t_V^\theta .
	\]
	Conversely, choose an open cover $\mathcal{V}^*$ of $\pi_1 Z$ of least cardinality such that $\diam(V,d_{2,n}) <\eps$ for all $V\in \mathcal{V}^*$, and use
	$t_V\leq N_{1,n}(Z,\eps)$ for each $V\in \mathcal{V}^*$. This gives
	\[
	N_{1,n}(Z,\eps)^\theta\leq Q_n(Z,\eps)
	\leq N_{2,n}(\pi_1 Z,\eps)\,N_{1,n}(Z,\eps)^\theta .
	\]
	Apply \eqref{eq:two-step-subset-entropy} and use $A\theta=a_1$.
	To obtain the last results, observe that
	$\htop^{\mathrm{UC}}(T_2,\pi_1 Z)\leq\htop^{\mathrm{UC}}(T_1,Z)$.
	The same argument applies to
	$\widehat\pi_1$ when $a_1>0$, which completes the proof.
\end{proof}

We now prove the first assertion in Theorem \ref{thm:covering-subset-laws}.

\begin{proof}[Proof of \eqref{eq:covering-induced-dichotomy}]
	Write $K=\overline Z$. 
	It is known that $\htop^{\mathrm{UC}}(T_1,K)=\htop^{\mathrm{UC}}(T_1,Z)$.
	The same result holds in the induced space. Moreover,
	$\overline{\Mcal(Z)}=\Mcal(K)$. Indeed, $\Mcal(K)$ is closed in
	$\Mcal(X_1)$ and contains $\Mcal(Z)$. Conversely, probability measures finitely supported on $K$ are dense in $\Mcal(K)$, and each of their atoms can be approximated by points of $Z$ without changing its
	mass. 
	It follows that
	\[
	\begin{aligned}
		\htop^{\mathrm{UC}}(T_{1\push},\Mcal(Z))
		=\htop^{\mathrm{UC}}(T_{1\push},\Mcal(K)).
	\end{aligned}
	\]
	By \cite[Theorem~1.1]{HuoWang2026}, the entropy of $\Mcal(K)$ is zero if
	$\htop^{\mathrm{UC}}(T_1,K)=0$ and is infinite if
	$\htop^{\mathrm{UC}}(T_1,K)>0$. Applying
	\cref{lem:covering-capacity-comparison} first to $Z$ and then to
	$\Mcal(Z)$ proves \eqref{eq:covering-induced-dichotomy}.
\end{proof}

For \eqref{eq:covering-empirical-formula}, an estimate in the
opposite direction to the product cover bound is needed. We use
the covers in the following lemma on the factor space.

\begin{lemma}
	\label{lem:covering-block-multiplicity}
	For each $\eps>0$ there is an integer $p\geq1$ such that, for every
	integer $L\geq1$, there exist a finite open cover $\Ucal_L$ of $X_2$
	and a number $\eta_L>0$ with the following properties:
	\begin{enumerate}
		\item every member of $\Ucal_L$ has $d_{2,L}$-diameter less than $\eps$;
		\item every open $d_{2,L}$-ball of radius $\eta_L$ meets at most
		$pL+1$ members of $\Ucal_L$.
	\end{enumerate}
\end{lemma}

\begin{proof}
	Fix $\varepsilon>0$. By compactness, choose $y_1,\ldots,y_p\in X_2$
	whose open $d_2$-balls of radius $\varepsilon/8$ cover $X_2$.
	For each $L\geq 1$, choose a set $S_L\subset(\varepsilon/4,\varepsilon/3)$
	of $pL+1$ distinct numbers. Choose $0<\eta_L<\varepsilon/8$ so that
	the closed intervals $[s-\eta_L,s+\eta_L]$, $s\in S_L$, are
	pairwise disjoint.
	
	For $s\in S_L$ and a word $\mathbf j=(j_0,\ldots,j_{L-1})\in
	\{1,\ldots,p\}^L$, let $U(s,\mathbf j)$ be the set of all $y\in X_2$
	such that, for every $0\leq t<L$,
	\[
	d_2(T_2^t y,y_{j_t})<s-\eta_L
	\quad\text{and}\quad
	d_2(T_2^t y,y_i)>s+\eta_L
	\quad\text{for all }1\leq i<j_t.
	\]
	Let $\mathcal U_L$ be the finite family of all nonempty open sets
	$U(s,\mathbf j)$.
	
	To see that $\mathcal U_L$ covers $X_2$, fix $y\in X_2$ and put
	\[
	D_y=\bigl\{d_2(T_2^t y,y_i):0\leq t<L,\ 1\leq i\leq p\bigr\}.
	\]
	Since $\#D_y\leq pL$, at most $pL$ of the $pL+1$ pairwise disjoint
	closed intervals meet $D_y$. Hence there exists $s\in S_L$ such that
	\[
	D_y\cap[s-\eta_L,s+\eta_L]=\varnothing.
	\]
	For each $0\leq t<L$, let $j_t$ be the least index satisfying
	$d_2(T_2^t y,y_{j_t})<s-\eta_L$. Such an index exists because
	$s-\eta_L>\varepsilon/8$. For every $i<j_t$,
	$d_2(T_2^t y,y_i)\geq s-\eta_L$, and the choice of $s$ implies that $d_2(T_2^t y,y_i)>s+\eta_L$.
	Thus $y\in U(s,\mathbf j)$ for $\mathbf j=(j_0,\ldots,j_{L-1})$.
	Moreover, $
	\operatorname{diam}( U(s,\mathbf j),d_{2,L})
	\leq 2(s-\eta_L)<\varepsilon$.
	
	Let $B$ be an open $d_{2,L}$-ball of radius $\eta_L$. Fix $s\in S_L$
	and suppose that $\mathbf j$ and $\mathbf k$ are distinct words.
	Choose an integer $t$ with $0\leq t<L$ such that $j_t\neq k_t$. Without loss of generality, we may assume that $j_t<k_t$. 
	For any
	$x\in U(s,\mathbf j)$ and $x'\in U(s,\mathbf k)$, we have
	\[
	d_2(T_2^t x,y_{j_t})<s-\eta_L,
	\qquad
	d_2(T_2^t x',y_{j_t})>s+\eta_L.
	\]
	Therefore
	\[
	\begin{aligned}
		d_{2,L}(x,x')
		&\geq d_2(T_2^t x,T_2^t x')\\
		&\geq d_2(T_2^t x',y_{j_t})-d_2(T_2^t x,y_{j_t})
		>2\eta_L,
	\end{aligned}
	\]
	and $B$ meets at
	most one set $U(s,\mathbf j)$ for each fixed $s\in S_L$. Since
	$\#S_L=pL+1$, it meets at most $pL+1$ members of $\mathcal U_L$.
\end{proof}

We are ready to prove the second assertion in Theorem \ref{thm:covering-subset-laws}.
\begin{proof}[Proof of \eqref{eq:covering-empirical-formula}]
	Fix $m\geq1$. For $i=1,2$ give $E_m(X_i)$ the metric
	\[
	\rho_{i,m}(e_{i,m}(\boldsymbol x),e_{i,m}(\boldsymbol y))
	=\min_{\sigma\in S_m}\max_{1\leq r\leq m}d_i(x_r,y_{\sigma(r)}).
	\]
	This is the quotient metric of $X_i^m$ with the maximum metric by
	the permutation action. It induces the weak$^*$ topology on
	$E_m(X_i)$ since $e_{i,m}$ is continuous, its domain is compact,
	and its fibers are the permutation orbits. 
	Besides, the inverse image of the image of an open set
	is the union of its coordinate permutations, $e_{i,m}$ is
	open onto its image. 
	Denote by
	$(\rho_{i,m})_n$ the Bowen metric for $T_{i\push}$.
	
	Write $Q_n^{(m)}(E_m(Z),\eps)$ for the value in
	\eqref{eq:two-step-subset-count} on the empirical tower with these
	metrics, i.e., 
	\[
	Q_n^{(m)}(E_m(Z),\eps)
	= \inf_{\mathcal V}\sum_{V\in\mathcal V}
	N_{1,n}^{(m)}\bigl(E_m(Z)\cap\widehat\pi_1^{-1}(V),\eps\bigr)^\theta,
	\]
	where $\mathcal V$ ranges over finite covers of
	$\widehat\pi_1(E_m(Z))=E_m(\pi_1(Z))$ by open subsets of $E_m(X_2)$
	of $(\rho_{2,m})_n$-diameter less than $\eps$.
	Let $D_i$ be a compatible metric on $\Mcal(X_i)$ and let
	$\bar D_i=D_i|_{E_m(X_i)\times E_m(X_i)}$. Since $T_{i\push}(E_m(X_i))\subset E_m(X_i)$,
	the corresponding Bowen metrics satisfy
	\[
	\bar D_{i,n}(\mu,\nu)
	=\max_{0\leq t<n}D_i(T_{i\push}^t\mu,T_{i\push}^t\nu)
	=D_{i,n}(\mu,\nu),
	\qquad \mu,\nu\in E_m(X_i).
	\]
	Write $Q_{n,D}^{M}(E_m(Z),\eps)$ and $Q_{n,\bar D}^{E}(E_m(Z),\eps)$ for the
	values in \eqref{eq:two-step-subset-count} on the induced and
	empirical towers, respectively. It is not hard to see that
	\[
	Q_{n,D}^{M}(E_m(Z),\eps)=Q_{n,\bar D}^{E}(E_m(Z),\eps)
	\ \text{for all } n\geq1 \text{ and } \eps>0.
	\]
    Moreover, $\bar D_i$ and $\rho_{i,m}$ induce the same topology on $E_m(X_i)$. We obtain
	\begin{align*}
	\htop^{\ba}(T_{1\push},E_m(Z))
	&= A\lim_{\eps\downarrow0}\limsup_{n\to\infty}
	\frac{1}{n}\log Q_{n, D}^{M}(E_m(Z),\eps) \\
	&=A\lim_{\eps\downarrow0}\limsup_{n\to\infty}
	\frac{1}{n}\log Q_{n,\bar D}^{E}(E_m(Z),\eps)\\
	&=A\lim_{\eps\downarrow0}\limsup_{n\to\infty}
	\frac{1}{n}\log Q_n^{(m)}(E_m(Z),\eps).
	\end{align*}
	
	For the upper bound, fix $n\geq1$ and $\eps>0$. Let
	$\mathcal V=\{V_j\}_{j\in J}$ be a finite open cover of $\pi_1(Z)$
	such that $\operatorname{diam}(V_j,d_{2,n})<\eps$ for every $j\in J$.
	Deleting the members disjoint from $\pi_1(Z)$, put
	\[
	B_j=Z\cap\pi_1^{-1}(V_j),
	\qquad
	t_j=N_{1,n}(B_j,\eps).
	\]
	For each $j\in J$, choose open sets $U_{j,1},\ldots,U_{j,t_j}$
	in $X_1$ such that
	\[
	B_j\subset\bigcup_{\ell=1}^{t_j}U_{j,\ell},
	\qquad
	\operatorname{diam}(U_{j,\ell},d_{1,n})<\eps
	\ \text{for each }1\leq\ell\leq t_j.
	\]
	For $i=1,2$ and $\boldsymbol x,\boldsymbol y\in X_i^m$, we have
	\[
	\begin{aligned}
		(\rho_{i,m})_n
		\bigl(e_{i,m}(\boldsymbol x),e_{i,m}(\boldsymbol y)\bigr)
		&=\max_{0\leq t<n}\min_{\sigma\in S_m}
		\max_{1\leq r\leq m}
		d_i(T_i^t x_r,T_i^t y_{\sigma(r)})\\
		&\leq\max_{1\leq r\leq m}d_{i,n}(x_r,y_r).
	\end{aligned}
	\]
	Consequently, for nonempty sets $C_1,\ldots,C_m\subset X_i$,
	\[
	\operatorname{diam} 
	(e_{i,m}(C_1\times\cdots\times C_m),(\rho_{i,m})_n)
	\leq\max_{1\leq r\leq m}\operatorname{diam} (C_r,d_{i,n}).
	\]
	
	For each $\boldsymbol j=(j_1,\ldots,j_m)\in J^m$, set $
	W_{\boldsymbol j}
	=e_{2,m}(V_{j_1}\times\cdots\times V_{j_m})$.
	Then $W_{\boldsymbol{j}}$ is relatively open in $E_m(X_2)$ and has
	$(\rho_{2,m})_n$-diameter less than $\eps$. Since $(V_j)_{j\in J}$
	covers $\pi_1(Z)$, we have
	\[
	\widehat\pi_1(E_m(Z))
	=e_{2,m}\bigl((\pi_1(Z))^m\bigr)
	\subset\bigcup_{\boldsymbol j\in J^m}W_{\boldsymbol j}.
	\]
	For each $\boldsymbol j\in J^m$, we also have
	\[
	E_m(Z)\cap\widehat\pi_1^{-1}(W_{\boldsymbol j})
	=e_{1,m}(B_{j_1}\times\cdots\times B_{j_m}).
	\]
	Indeed, if $\boldsymbol x=(x_1,\ldots,x_m)\in Z^m$, then $
	\widehat\pi_1(e_{1,m}(\boldsymbol x))
	=e_{2,m}(\pi_1(x_1),\ldots,\pi_1(x_m))$.
	Since the fibers of $e_{2,m}$ are the permutation orbits, $\widehat\pi_1(e_{1,m}(\boldsymbol x))$ belongs to $W_{\boldsymbol j}$ if and only if there exists
	$\sigma\in S_m$ such that $
	\pi_1(x_{\sigma(r)})\in V_{j_r}$, $1\leq r\leq m$.
	That is, $x_{\sigma(r)}\in B_{j_r}$ for every $r$. 
	Therefore, we have
	\[
	E_m(Z)\cap\widehat\pi_1^{-1}(W_{\boldsymbol j})
	\subset
	\bigcup_{\ell_1=1}^{t_{j_1}}\cdots
	\bigcup_{\ell_m=1}^{t_{j_m}}
	e_{1,m}\bigl(U_{j_1,\ell_1}\times\cdots\times U_{j_m,\ell_m}\bigr).
	\]
	Each member of the cover on the right hand side is relatively open in $E_m(X_1)$ and has
	$(\rho_{1,m})_n$-diameter less than $\eps$. Hence
	\[
	N_{1,n}^{(m)}
	\bigl(E_m(Z)\cap\widehat\pi_1^{-1}(W_{\boldsymbol j}),\eps\bigr)
	\leq\prod_{r=1}^m t_{j_r}.
	\]
	Since $\mathcal{W}:= \{W_{\boldsymbol j}\}_{\boldsymbol j\in J^m}$ is an admissible cover in the definition of $Q_n^{(m)}$, we have
	\[
	\begin{aligned}
		Q_n^{(m)}(E_m(Z),\eps)
		&\leq\sum_{\boldsymbol j\in J^m}
		\left(\prod_{r=1}^m t_{j_r}\right)^\theta\\
		&=\left(\sum_{j\in J}t_j^\theta\right)^m
		=\left(\sum_{j\in J}
		N_{1,n}(Z\cap\pi_1^{-1}(V_j),\eps)^\theta\right)^m.
	\end{aligned}
	\]
	Taking the infimum over all admissible $\mathcal V$ gives $
	Q_n^{(m)}(E_m(Z),\eps)\leq Q_n(Z,\eps)^m$.
	
	For the lower bound, fix $\eps>0$ and an integer $L\geq1$. By Lemma
	\ref{lem:covering-block-multiplicity}, there exist $p=p(\eps)$,
	$\eta_L>0$, and a finite open cover $\Ucal_L$ of $X_2$ such that
	\begin{align*}
	&\operatorname{diam}(U,d_{2,L})<\eps
	\quad\text{for all } (U\in\Ucal_L),
    \\
	\#\bigl\{U\in&\Ucal_L:
	U\cap B_{d_{2,L}}(y,\eta_L)\ne\varnothing\bigr\}
	\leq pL+1,\quad y\in X_2.
	\end{align*}
	Since the maps $T_i^t$, $i=1,2$, $0\leq t<L$, are uniformly
	continuous, there exists $\delta>0$ such that
	\begin{align*}
		d_1(x,x')<\delta
		&\ \Longrightarrow\
		d_{1,L}(x,x')
		<\eps/7,\\
		d_2(y,y')<\delta
		&\ \Longrightarrow\
		d_{2,L}(y,y')
		<\eta_L.
	\end{align*}
	Let $q\geq1$ and put $n=qL$. For $i=1,2$, we have
	\[
	d_{i,n}(z,z')
	=\max_{0\leq b<q}d_{i,L}(T_i^{bL}z,T_i^{bL}z').
	\]
	For $v=(U_0,\ldots,U_{q-1})\in\Ucal_L^q$, set
	\[
	V_v=\bigcap_{b=0}^{q-1}T_2^{-bL}U_b,\qquad
	Z_v=Z\cap\pi_1^{-1}(V_v),\qquad
	\mathcal I_q=\{v\in\Ucal_L^q:Z_v\ne\varnothing\}.
	\]
	For each $y\in\pi_1(Z)$, choose $U_b\in\Ucal_L$ with
	$T_2^{bL}y\in U_b$ for $0\leq b<q$. Then $y\in V_v$ for
	$v=(U_0,\ldots,U_{q-1})\in\mathcal I_q$. Moreover, each $V_v$ is
	open and
	\[
	\operatorname{diam}_{d_{2,n}}V_v
	\leq\max_{0\leq b<q}\operatorname{diam}(U_b,d_{2,L})<\eps.
	\]
	Thus $(V_v)_{v\in\mathcal I_q}$ is an admissible cover of
	$\pi_1(Z)$.
	
	For each $v\in\mathcal I_q$, choose a maximal
	$(d_{1,n},\eps/3)$-separated subset $F_v$ of $Z_v$.
	Then, we have $
	Z_v\subset\bigcup_{x\in F_v}B_{d_{1,n}}(x,\eps/3)$, $N_{1,n}(Z_v,\eps)\leq |F_v|$, and
	\begin{equation}
		Q_n(Z,\eps)
		\leq\sum_{v\in\mathcal I_q}N_{1,n}(Z_v,\eps)^\theta
		\leq\sum_{v\in\mathcal I_q}|F_v|^\theta.
		\label{eq:covering-block-sum}
	\end{equation}
	Now fix an arbitrary two-step $\delta$-cover of $E_m(Z)$ on the empirical tower. Denote by $(W_j)_{j\in J}$ for $\widehat\pi_1(E_m(Z))$
	and by $(H_{j,\ell})_{\ell=1}^{t_j}$ for each $W_j$.
	That is,
	\[
	\widehat\pi_1(E_m(Z))\subset\bigcup_{j\in J}W_j,\qquad
	E_m(Z)\cap\widehat\pi_1^{-1}(W_j)
	\subset\bigcup_{\ell=1}^{t_j}H_{j,\ell},
	\]
	with $
	\operatorname{diam}(W_j,(\rho_{2,m})_n)<\delta$ and $
	\operatorname{diam}(H_{j,\ell},(\rho_{1,m})_n)<\delta$.
	For $\boldsymbol v=(v_1,\ldots,v_m)\in\mathcal I_q^m$, write
	$j\sim\boldsymbol v$ if
	\[
	e_{2,m}^{-1}(W_j)\cap
	(V_{v_1}\times\cdots\times V_{v_m})\ne\varnothing.
	\]
	We claim that
	\begin{align}
		\prod_{r=1}^m|F_{v_r}|
		&\leq (m!)^q\sum_{j\sim\boldsymbol v}t_j,
		\label{eq:covering-inner-incidence}\\
		\#\{\boldsymbol v\in\mathcal I_q^m:j\sim\boldsymbol v\}
		&\leq [m!(pL+1)^m]^q.
		\label{eq:covering-outer-incidence}
	\end{align}

	We first prove the lower bound in \eqref{eq:covering-empirical-formula}. Since $0<\theta\leq1$,
	\eqref{eq:covering-inner-incidence} gives, for each
	$\boldsymbol v=(v_1,\ldots,v_m)\in\mathcal I_q^m$,
	\[
	\prod_{r=1}^m|F_{v_r}|^\theta
	\leq (m!)^{q\theta}
	\left(\sum_{j\sim\boldsymbol v}t_j\right)^\theta
	\leq (m!)^{q\theta}\sum_{j\sim\boldsymbol v}t_j^\theta.
	\]
	Using
	\eqref{eq:covering-block-sum} and \eqref{eq:covering-outer-incidence},
	we obtain
	\begin{align*}
		Q_{qL}(Z,\eps)^m
		&\leq \left(\sum_{v\in\mathcal I_q}|F_v|^\theta\right)^m =\sum_{\boldsymbol v\in\mathcal I_q^m}
		\prod_{r=1}^m|F_{v_r}|^\theta\\
		&\leq (m!)^{q\theta}
		\sum_{\boldsymbol v\in\mathcal I_q^m}
		\sum_{j\sim\boldsymbol v}t_j^\theta
		=(m!)^{q\theta}\sum_{j\in J}t_j^\theta
		\#\{\boldsymbol v\in\mathcal I_q^m:j\sim\boldsymbol v\}\\
		&\leq \bigl[(m!)^{1+\theta}(pL+1)^m\bigr]^q
		\sum_{j\in J}t_j^\theta.
	\end{align*}
	The two-step $\delta$-cover of $E_m(Z)$ on the empirical tower was arbitrary. Taking the
	infimum of $\sum_{j\in J}t_j^\theta$ gives
	\[
	Q_{qL}(Z,\eps)^m
	\leq \bigl[(m!)^{1+\theta}(pL+1)^m\bigr]^q
	Q_{qL}^{(m)}(E_m(Z),\delta).
	\]

	We thus obtain
	\begin{align*}
		mA\limsup_{n\to\infty}\frac{\log Q_n(Z,\eps)}{n}
		&\leq A\limsup_{q\to\infty}
		\frac{\log Q_{qL}^{(m)}(E_m(Z),\delta)}{qL}\\
		&\quad +\frac{A}{L}
		\bigl((1+\theta)\log(m!)+m\log(pL+1)\bigr)\\
		&\leq \htop^{\ba}(T_{1\push},E_m(Z))
		+\frac{A}{L}
		\bigl((1+\theta)\log(m!)+m\log(pL+1)\bigr).
	\end{align*}
	Note that $p=p(\eps)$ is independent of $L$.
	Letting $L\to\infty$ and $\eps\downarrow0$ gives
	\[
	m\htop^{\ba}(T_1,Z)
	\leq \htop^{\ba}(T_{1\push},E_m(Z)).
	\]
	Together with the upper bound proved above, it gives
	\eqref{eq:covering-empirical-formula} once the two claimed
	estimates are established.
	
	To prove \eqref{eq:covering-inner-incidence}, fix
	$\boldsymbol v=(v_1,\ldots,v_m)\in\mathcal I_q^m$ and put
	$P_{\boldsymbol v}=F_{v_1}\times\cdots\times F_{v_m} $. For $j\in J$ and
	$1\leq\ell\leq t_j$, set
	\[
	P_{j,\ell}
	=\bigl\{\boldsymbol x\in P_{\boldsymbol v}:
	e_{1,m}(\boldsymbol x)\in
	H_{j,\ell}\cap\widehat\pi_1^{-1}(W_j)\bigr\}.
	\]
	It is easy to see that $\{P_{j,\ell}\}_{j \in J,\ 1\leq\ell\leq t_j}$ covers
	$P_{\boldsymbol v}$. Moreover, if $\boldsymbol x\in P_{j,\ell}$,
	then
	\[
	(\pi_1(x_1),\ldots,\pi_1(x_m))
	\in e_{2,m}^{-1}(W_j)\cap V_{v_1}\times\cdots\times V_{v_m},
	\]
	so $j\sim\boldsymbol v$. 
	Fix a nonempty $P_{j,\ell}$ and choose
	$\boldsymbol z\in P_{j,\ell}$. For each $\boldsymbol x\in P_{j,\ell}$
	and $0\leq b<q$, we have
	\[
	\min_{\sigma\in S_m}\max_{1\leq r\leq m}
	d_1(T_1^{bL}x_r,T_1^{bL}z_{\sigma(r)})
	\leq (\rho_{1,m})_n
	\bigl(e_{1,m}(\boldsymbol x),e_{1,m}(\boldsymbol z)\bigr)
	<\delta.
	\]
	Denote a minimizing permutation by
	$\sigma_b(\boldsymbol x)\in S_m$ on the left hand side of the above inequality.
	Thus,
	\[
	d_{1,L}\bigl(T_1^{bL}x_r,
	T_1^{bL}z_{\sigma_b(\boldsymbol x)(r)}\bigr)
	<\eps/7
	\quad \text{for all } 1\leq r\leq m\ \text{and }0\leq b<q.
	\]
	If $\boldsymbol x,\boldsymbol x'\in P_{j,\ell}$ satisfy $\sigma_b(\boldsymbol{x})=\sigma_b(\boldsymbol x')$ for every $0\leq b<q$, write $\sigma_b=\sigma_b(\boldsymbol{x})=\sigma_b(\boldsymbol x') $. Then, for every $1\leq r\leq m$,
	\begin{align*}
		d_{1,n}(x_r,x'_r)
		&=\max_{0\leq b<q}d_{1,L}(T_1^{bL}x_r,T_1^{bL}x'_r)\\
		&\leq\max_{0\leq b<q}
		\bigl(d_{1,L}(T_1^{bL}x_r,T_1^{bL}z_{\sigma_b(r)})
		+d_{1,L}(T_1^{bL}z_{\sigma_b(r)},T_1^{bL}x'_r)\bigr)\\
		&<2\eps/7<\eps/3.
	\end{align*}
	Since $x_r,x'_r\in F_{v_r}$ and $F_{v_r}$ is $(d_{1,n},\eps/3)$-separated,
	we have $x_r=x'_r$ for every $r$. Thus
	$\boldsymbol x\mapsto(\sigma_b(\boldsymbol x))_{b=0}^{q-1}$
	is an injection from $P_{j,\ell}$ into $S_m^q$. Consequently,
	\[
	\prod_{r=1}^m|F_{v_r}|
	=|P_{\boldsymbol v}|
	\leq\sum_{j\sim\boldsymbol v}\sum_{\ell=1}^{t_j}|P_{j,\ell}|
	\leq(m!)^q\sum_{j\sim\boldsymbol v}t_j,
	\]
	which proves \eqref{eq:covering-inner-incidence}.
	
	Finally, to prove \eqref{eq:covering-outer-incidence}, fix $j\in J$
	and choose $\boldsymbol y^0\in e_{2,m}^{-1}(W_j)$. For
	$0\leq b<q$ and $1\leq s\leq m$, define
	\[
	\mathcal A_{b,s}
	=\bigl\{U\in\Ucal_L:
	U\cap B_{d_{2,L}}(T_2^{bL}y_s^0,\eta_L)\ne\varnothing\bigr\}.
	\]
	By Lemma \ref{lem:covering-block-multiplicity},
	$|\mathcal A_{b,s}|\leq pL+1$. If $j\sim\boldsymbol v$, write
	$v_r=(U_{r,0},\ldots,U_{r,q-1})$ and choose
	\[
	\boldsymbol y\in e_{2,m}^{-1}(W_j)\cap V_{v_1}\times \cdots\times V_{v_m}.
	\]
	Since $W_j$ has $(\rho_{2,m})_n$-diameter less than $\delta$,
	for each $0\leq b<q$ there exists $\tau_b\in S_m$ such that
	\[
	\max_{1\leq r\leq m}
	d_2(T_2^{bL}y_r,T_2^{bL}y_{\tau_b(r)}^0)<\delta.
	\]
	Hence, by the choice of $\delta$ and the definition of $V_{v_r}$,
	\[
	T_2^{bL}y_r\in
	U_{r,b}\cap B_{d_{2,L}}(T_2^{bL}y_{\tau_b(r)}^0,\eta_L)
	\qquad(1\leq r\leq m).
	\]
	It follows that the ordered tuple on $b$ satisfies
	\[
	(U_{1,b},\ldots,U_{m,b})
	\in\bigcup_{\tau\in S_m} \mathcal A_{b,\tau(1)} \times\cdots\times \mathcal A_{b,\tau(m)}.
	\]
	For each $0\leq b<q$, there are at most
	$\sum_{\tau\in S_m}\prod_{r=1}^m|\mathcal A_{b,\tau(r)}|
	\leq m!(pL+1)^m$
	possible ordered tuples. Since these $q$ ordered tuples uniquely
	determine $\boldsymbol v$, we conclude that
	\[
	\#\{\boldsymbol v\in\mathcal I_q^m:j\sim\boldsymbol v\}
	\leq [m!(pL+1)^m]^q.
	\]
	This proves \eqref{eq:covering-outer-incidence} and completes the
	proof. 
\end{proof}

\subsection{Feng--Huang weighted entropy of subsets}
\label{sec:subsets}
We turn to the finite tower \eqref{eq:discrete-tower}, with arbitrary $k\geq 2$, and use the support convention \eqref{eq:supported-measure-subset} for $Z\subset X_1$. Applying
Definition \ref{def:FH-subset} in the induced tower defines
$\hFH^{\ba}(T_{1\push},\Mcal(Z))$. Explicitly, its weighted Bowen balls are
\begin{align*}
    \widehat B_n^{\ba}(\eta,\eps)=\{\nu\in\Mcal(X_1):
    &\ \rho_i((T_i)_{\push}^j\widehat\tau_{i-1}\eta,
    (T_i)_{\push}^j\widehat\tau_{i-1}\nu)<\eps,
    \notag\\[-1mm]
    &\ 0\leq j<\lceil A_i n\rceil,\  1\leq i\leq k\},
\end{align*}
where $\rho_i$ is any compatible metric on $\Mcal(X_i)$.
We write $\hB(T,Z)$ for ordinary Bowen entropy, obtained from the same
covering construction with the ordinary balls
$B_n^T(x,\eps)=\{y:d(T^jx,T^jy)<\eps\text{ for }0\leq j<n\}$; see 
\cite{Bowen1973,FengHuang2012}.

\begin{lemma}
    \label{lem:FH-Bowen-comparison}
    For every nonempty $Z\subset X_1$,
    \begin{equation}\label{eq:FH-Bowen-comparison}
        a_1\hB(T_1,Z)\leq\hFH^{\ba}(T_1,Z)\leq A\hB(T_1,Z).
    \end{equation}
    The same inequalities hold on the induced tower for every subset of
    $\Mcal(X_1)$.
\end{lemma}

\begin{proof}
	Fix $c>0$. For $N\in\N$, $\eps>0$, and $s,t\geq0$, define
	\[
	\mathscr C_{N,\eps}^{(c),s}(Z)
	=
	\inf\left\{
	\sum_{j\in I}e^{-sn_j}:
	\begin{array}{l}
		Z\subset\displaystyle\bigcup_{j\in I}
		B_{\lceil cn_j\rceil}^{T_1}(x_j,\eps),\\
		x_j\in X_1,\quad n_j\in\N,\quad n_j\geq N
	\end{array}
	\right\},
	\]
	and let
	\[
	\mathscr C_{N,\eps}^{B,t}(Z)
	=
	\inf\left\{
	\sum_{j\in I}e^{-t\ell_j}:
	\begin{array}{l}
		Z\subset\displaystyle\bigcup_{j\in I}
		B_{\ell_j}^{T_1}(x_j,\eps),\\
		x_j\in X_1,\quad \ell_j\in\N,\quad \ell_j\geq N
	\end{array}
	\right\}.
	\]
	In both definitions, the infimum is taken over all finite or
	countable covers of the indicated form.
	The conversions $\ell=\lceil cn\rceil$ and
	$n=\lfloor\ell/c\rfloor$ give, for all sufficiently large $N$,
	\begin{align*}
		\mathscr C_{\lceil cN\rceil,\eps}^{B,s/c}(Z)
		&\leq\mathscr C_{N,\eps}^{(c),s}(Z),\\
		\mathscr C_{N,\eps}^{(c),s}(Z)
		&\leq e^s\mathscr C_{\lceil c(N+1)\rceil,\eps}^{B,s/c}(Z).
	\end{align*}
	Indeed, $e^{-(s/c)\lceil cn\rceil}\leq e^{-sn}$. 
	Thus \[
	\lim_{\eps\downarrow0}
	\inf\left\{
	s\geq0:
	\lim_{N\to\infty}
	\mathscr C_{N,\eps}^{(c),s}(Z)=0
	\right\}
	=c\hB(T_1,Z).
	\]
	
	For every $\eps>0$, uniform continuity of the factor maps gives
	$\delta>0$ such that, for every $x$ and $n$,
	\[
	B_{\lceil An\rceil}^{T_1}(x,\delta)
	\subset B_n^{\ba}(x,\eps)
	\subset B_{\lceil a_1n\rceil}^{T_1}(x,\eps).
	\]
	Taking $c=a_1$ and $c=A$, respectively, we obtain
	\begin{align*}
		a_1\hB(T_1,Z)
		&=\lim_{\eps\downarrow0}
		\inf\left\{
		s\geq0:
		\lim_{N\to\infty}
		\mathscr C_{N,\eps}^{(a_1),s}(Z)=0
		\right\}\\
		&\leq \hFH^{\ba}(T_1,Z)\\
		&\leq \lim_{\eps\downarrow0}
		\inf\left\{
		s\geq0:
		\lim_{N\to\infty}
		\mathscr C_{N,\delta(\eps)}^{(A),s}(Z)=0
		\right\}\\
		&=A\hB(T_1,Z).
	\end{align*}
	Applying the above argument to $\Mcal(X_i)$, $T_{i\push}$, and the factor maps
	$\widehat\pi_i$ proves the corresponding inequalities
	for the induced tower.
\end{proof}

The Dirac embeddings also give a comparison between the two subset weighted entropies, without any compactness or invariance assumption on the subset.

\begin{proposition}
    \label{prop:subset-Dirac}
    For every nonempty $Z\subset X_1$,
    \begin{equation}\label{eq:subset-Dirac}
        \hFH^{\ba}(T_1,Z)
        \leq\hFH^{\ba}(T_{1\push},\Mcal(Z)).
    \end{equation}
    In particular, if $\hFH^{\ba}(T_{1 \push},\Mcal(Z))=0$, then $\hFH^{\ba}(T_1,Z)=0$.
\end{proposition}

\begin{proof}
	Choose compatible metrics $\rho_i$ on $\Mcal(X_i)$ and put
	$d_i(x,y)=\rho_i(\Delta_i x,\Delta_i y)$.
	By \eqref{eq:Dirac-tower-compatibility},
	\[
	\Delta_1(B_n^{\ba}(x,\eps))
	=\widehat B_n^{\ba}(\Delta_1x,\eps)\cap\Delta_1(X_1).
	\]
	If $\Delta_1z\in\widehat B_n^{\ba}(\eta,\eps)\cap\Delta_1(Z)$,
	then
	\[
	\widehat B_n^{\ba}(\eta,\eps)\cap\Delta_1(Z)
	\subset\widehat B_n^{\ba}(\Delta_1z,2\eps)\cap\Delta_1(Z).
	\]
	Letting $\eps\downarrow0$ yields
	\[
	\hFH^{\ba}(T_1,Z)
	=\hFH^{\ba}(T_{1\push},\Delta_1(Z))
	\leq\hFH^{\ba}(T_{1\push},\Mcal(Z)).
	\]
\end{proof}

    

For compact subsets, we use the following implication established by
Huo and Wang \cite[Proposition~5.1]{HuoWang2026}, i.e.,
\begin{equation}\label{eq:ordinary-compact-amplification}
    \hB(T,E)>0\ \Longrightarrow\ 
    \hB(T_{\push},\Mcal(E))=+\infty,
    \quad E\ne\varnothing\text{ compact}.
\end{equation}
The corresponding result for weighted entropy is given as follows.

\begin{proposition}
    \label{prop:positive-subset}
    For every nonempty compact $Z\subset X_1$,
    $$
    \hFH^{\ba}(T_1,Z)>0\ \Longrightarrow\ 
    \hFH^{\ba}(T_{1\push},\Mcal(Z))=+\infty.
    $$
\end{proposition}

\begin{proof}
    The upper bound in \eqref{eq:FH-Bowen-comparison} implies
    $\hB(T_1,Z)>0$. Applying \eqref{eq:ordinary-compact-amplification} and the induced lower bound in Lemma \ref{lem:FH-Bowen-comparison}, we obtain
    $$
    \hFH^{\ba}(T_{1\push},\Mcal(Z))
    \geq a_1\hB(T_{1\push},\Mcal(Z))=+\infty.
    $$ 
\end{proof}

For the restricted factor tower, we have the following result.

\begin{proposition}
    \label{prop:invariant-subset}
    Let $Z\subset X_1$ be nonempty and compact, with $T_1Z=Z$. Then
    $$
    \hFH^{\ba}(T_{1\push},\Mcal(Z))=
    \begin{cases}
        0,&\hFH^{\ba}(T_1,Z)=0,\\
        +\infty,&\hFH^{\ba}(T_1,Z)>0.
    \end{cases}
    $$
For every $m\geq1$, one also has
\begin{align*}
\hFH^{\ba}(T_{1\push},E_m(Z))
=m\hFH^{\ba}(T_1,Z),
\qquad E_m(Z)=e_{1,m}(Z^m).
\end{align*}
\end{proposition}

\begin{proof}
	Put $Z_i=\tau_{i-1}(Z)$ and let $\mathbf Z$ be the restricted
	tower. Then $T_iZ_i=Z_i$ and
	$\pi_i(Z_i)=Z_{i+1}$. Its induced and empirical towers have
	spaces $\Mcal(Z_i)$ and $E_m(Z_i)$, respectively.
	Recentering ambient covering balls in the relevant first space
	with the radius doubled gives
	\begin{align*}
		\hFH^{\ba}(T_1,Z)&=\htop^{\ba}(\Z,\mathbf Z),\\
		\hFH^{\ba}(T_{1\push},\Mcal(Z))
		&=\htop^{\ba}(\Z,\Mcal\mathbf Z),\\
		\hFH^{\ba}(T_{1\push},E_m(Z))
		&=\htop^{\ba}(\Z,\mathbf E_m(\mathbf Z)).
	\end{align*}
	Applying Corollaries
	\ref{cor:discrete-time}, \ref{cor:FH-empirical} to $\mathbf Z$ completes the proof.
\end{proof}

The next proposition shows that zero weighted entropy need not be preserved for compact subsets that are not invariant. 
We adapt the alternating block
construction in \cite[Theorem~5.3]{HuoWang2026} to the bilateral shift and arbitrary admissible weights. 

\begin{proposition}
    \label{prop:weighted-subset-counterexample}
    Let $X=\{0,1\}^{\Z}$, let $T$ be the left shift, and take the identity
    factor tower with $X_i=X$, $T_i=T$, and $\pi_i=\id_X$. There is a nonempty
    compact $Z\subset X$, independent of $k$ and $\ba$, such that
    \begin{align*}
        \hFH^{\ba}(T,Z)=0,
        \qquad
        \hFH^{\ba}(T_{\push},\Mcal(Z))=+\infty
    \end{align*}
    for every $k\geq2$ and every admissible weight vector.
\end{proposition}

\begin{proof}
    Equip $X$ with the compatible metric
    $$
    d(x,y)=\sup_{j\in\Z}2^{-|j|}|x_j-y_j|.
    $$
    We equip every factor with this metric. Since every factor is the identity, we have
    \begin{equation}\label{eq:identity-weighted-ball}
        B_n^{\ba}(x,\eps)=B_{\lceil An\rceil}^T(x,\eps),
        \qquad A=\sum_{i=1}^k a_i.
    \end{equation}
    The corresponding equality holds in the induced tower when the same
    compatible metric is used at each level.
    
    Let $\mathbb{Z}_{+}=\{0,1,2,\ldots\}$, and set
    $$
    N_0=0,\qquad N_r=2^{2^r}\quad(r\geq1).
    $$
    Partition $\mathbb{Z}_{+}$ into the sets
    \begin{align*}
    S_0=\bigcup_{r\geq0}([N_{2r},N_{2r+1})\cap\Z),\qquad 
    S_1=\mathbb{Z}_{+}\setminus S_0.
    \end{align*}
    For $i=0,1$, define
    \begin{align*}
    K_i=\{x\in X:x_j=0\text{ for every }j\notin S_i\},
    \qquad Z=K_0\cup K_1.
    \end{align*}
    Both $K_i$ are compact, and all their negative coordinates vanish. Hence
    $Z$ and $\Mcal(Z)$ are compact.  Notice that the sequence whose only nonzero coordinates are $4$ and $5$ belongs to $K_1$, whereas
    its image has nonzero coordinates $3\in S_0$ and $4\in S_1$ and belongs to neither $K_0$ nor $K_1$. Hence $Z$ is not invariant. 
    
    We first prove that $\hFH^{\ba}(T,Z)=0$. Fix $\eps>0$ and choose an integer
    $L\geq0$ such that $2^{-(L+1)}<\eps$. Prescribing the coordinates in
    $[0,\lceil An\rceil+L)$ partitions $K_i$ into at most
    \begin{equation}\label{eq:alternating-cover-count}
        2^{|S_i\cap[0,\lceil An\rceil+L)|}
    \end{equation}
    nonempty cylinders, each contained in a weighted $n$-Bowen ball of radius
    $\eps$. Indeed, these coordinates, together with the fixed negative
    coordinates, determine the window $[-L,L]$ at every observed time.
    
    For each $i$, choose the infinitely many endpoints $N_r$ for which
    $[N_{r-1},N_r)$ belongs to the other time set. Then
    $$
    |S_i\cap[0,N_r)|\leq N_{r-1},
    \qquad \frac{N_{r-1}}{N_r}\longrightarrow0.
    $$
    Put $n_r=\lfloor(N_r-L-1)/A\rfloor$. For large $r$,
    $n_r\to\infty$ and $\lceil An_r\rceil+L\leq N_r$. Thus, for every $s>0$,
    the cover in \eqref{eq:alternating-cover-count} has total cost at most
    \begin{align*}
        \exp\bigl(N_{r-1}\log2-sn_r\bigr)\longrightarrow0.
    \end{align*}
    It follows that $\mathscr C_{N,\eps}^{\ba,s}(T,K_i)=0$ for every $N \ge 1$.
    For a given $N$, combine arbitrarily small cost covers of the two $K_i$,
    using their respective length sequences. Such mixed lengths are allowed
    in \eqref{eq:FH-subset-content}. Therefore
    \begin{align*}
        \hFH^{\ba}(T,Z)=0.
    \end{align*}
    
    Next, we prove that $\hFH^{\ba}(T_{\push},\Mcal(Z))=+\infty$. Define
    $$
    q(\eta)=\int_X x_0\,d\eta(x).
    $$
    Choose a compatible weak$^*$ metric $\rho_0$ on $\Mcal(X)$ and set
    $\rho(\eta,\nu)=\rho_0(\eta,\nu)+|q(\eta)-q(\nu)|$. Then $\rho$ is also compatible metric on $\Mcal(X)$ and satisfies
    \begin{equation}\label{eq:coordinate-observation-metric}
        |q(\eta)-q(\nu)|\leq\rho(\eta,\nu).
    \end{equation}
    We equip every level of the induced tower with $\rho$.
    
    Fix $m\geq1$, and let
    $$
    c_r=\frac{2^{r-1}}{2^m-1}\quad(1\leq r\leq m),
    \qquad
    \Omega_m=(\{0,1\}^{\mathbb{Z}_{+}})^m.
    $$
    For a one-sided sequence $u^r$ and $i\in\{0,1\}$, define
    $p_i(u^r)\in K_i$ by retaining its coordinates on $S_i$ and setting all
    other coordinates equal to zero. The map
    \begin{equation}\label{eq:finite-atomic-subset-encoding}
        \Phi_m(u)=\frac12\sum_{r=1}^m c_r
        \bigl(\delta_{p_0(u^r)}+\delta_{p_1(u^r)}\bigr),
        \qquad u=(u^1,\ldots,u^m)\in\Omega_m,
    \end{equation}
    is continuous and takes values in $\Mcal(Z)$. Since $S_0$ and $S_1$ are
    complementary, for every $j\geq0$ we have
    \begin{equation}\label{eq:binary-coordinate-encoding}
        q(T_{\push}^j\Phi_m(u))
        =\frac{1}{2(2^m-1)}\sum_{r=1}^m2^{r-1}u_j^r.
    \end{equation}
    The values taken in \eqref{eq:binary-coordinate-encoding} determine the entire
    vector $(u_j^1,\ldots,u_j^m)$, and distinct values are separated by at least
    $$
    \Delta_m=\frac1{2(2^m-1)}.
    $$
    
    Let $\kappa=\frac12\delta_0+\frac12\delta_1$ be the uniform
    probability measure on $\{0,1\}$, and define
    \[
    \lambda_m
    =\left(\bigotimes_{j=0}^{\infty}\kappa\right)^{\otimes m}
    \quad\text{on}\quad
    \Omega_m=(\{0,1\}^{\Z_{+}})^m.
    \]
    Explicitly, for every finite
    $J\subset\{1,\ldots,m\}\times\Z_{+}$ and every
    $\omega\in\{0,1\}^J$,
    \[
    \lambda_m\left(
    \left\{u\in\Omega_m:
    u_j^r=\omega(r,j)\text{ for all }(r,j)\in J
    \right\}\right)
    =2^{-|J|}.
    \]
    Set
    $\eta_m=(\Phi_m)_{\push}\lambda_m$. Then
    $\eta_m(\Mcal(Z))=1$. Choose $0<\eps_m<\Delta_m/2$.
    If two image points $\Phi_m(u)$ and $\Phi_m(v)$ belong to the same
    induced weighted $n$-Bowen ball of radius $\eps_m$, then
    \eqref{eq:identity-weighted-ball} and
    \eqref{eq:coordinate-observation-metric} give
    $$
    |q(T_{\push}^j\Phi_m(u))-q(T_{\push}^j\Phi_m(v))|
    <2\eps_m<\Delta_m,
    \quad 0\leq j<\lceil An\rceil.
    $$
    Consequently, $u_j^r=v_j^r$ for all $r\leq m$ and all
    $0\leq j<\lceil An\rceil$. This argument also applies when the center of
    the ball is outside the image of $\Phi_m$. Its preimage, if nonempty, is
    therefore contained in a single cylinder specifying $m\lceil An\rceil$ positions. Hence every $\nu\in\Mcal(X)$ satisfies
    \begin{equation}\label{eq:induced-subset-ball-mass}
        \eta_m(\widehat B_n^{\ba}(\nu,\eps_m))
        \leq2^{-m\lceil An\rceil}\leq e^{-mA(\log2)n}.
    \end{equation}
    
    Fix $0\leq s<mA\log2$ and any countable cover of
    $\Mcal(Z)$ by balls $\widehat B_{n_\ell}^{\ba}(\nu_\ell,\eps_m)$ with
    $n_\ell\geq N$. By \eqref{eq:induced-subset-ball-mass},
    \begin{align*}
        \sum_\ell e^{-sn_\ell}
        \geq e^{(mA\log2-s)N}
        \sum_\ell\eta_m(\widehat B_{n_\ell}^{\ba}(\nu_\ell,\eps_m))
        \notag
        \geq e^{(mA\log2-s)N}.
    \end{align*}
    The right-hand side tends to infinity as $N\to\infty$. Thus
    $\hFH^{\ba}(T_{\push},\Mcal(Z),\eps_m)\geq mA\log2$.
    Since $\eps_m<\Delta_m/2=\frac1{4(2^m-1)} \to 0$, 
    \[
    \hFH^{\ba}(T_{\push},\Mcal(Z))\geq mA\log2
    \]
    holds for every $m \ge 1$.
    Letting $m\to\infty$ proves
    $\hFH^{\ba}(T_{\push},\Mcal(Z))=+\infty$ and completes the proof.
\end{proof}

We are ready to prove Theorem \ref{thm:intro-subsets}.
\begin{proof}[Proof of \cref{thm:intro-subsets}]
	Assertions \textup{(i)}, \textup{(ii)}, and \textup{(iii)} follow
	from Proposition \ref{prop:positive-subset}, Proposition \ref{prop:invariant-subset}, and Proposition
	\ref{prop:weighted-subset-counterexample}, respectively.
\end{proof}

The following corollary shows that the invariance hypothesis
in the empirical entropy formula of Proposition \ref{prop:invariant-subset}
cannot be omitted.
\begin{corollary}
\label{cor:noninvariant-empirical}
Let $Z$ be the compact set constructed in Proposition
\ref{prop:weighted-subset-counterexample}, and put
\[
E_2(Z)=\left\{\frac12(\delta_x+\delta_y):x,y\in Z\right\}.
\]
For every admissible weight vector on the identity tower,
\begin{align*}
\hFH^{\ba}(T_{\push},E_2(Z))=A\log2,
\qquad A=\sum_{i=1}^k a_i.
\end{align*}
\end{corollary}

\begin{proof}
Retain $K_0,K_1,S_0,S_1,N_r$ and the metric $\rho$ from the proof
of Proposition \ref{prop:weighted-subset-counterexample}. Define
\[
C_{01}=\left\{\frac12(\delta_x+\delta_y):
x\in K_0,\ y\in K_1\right\}.
\]
Then
\[
E_2(Z)=E_2(K_0)\cup E_2(K_1)\cup C_{01}.
\]
We first estimate the three terms separately.

Fix $\eps>0$. Uniform continuity of $e_2$ gives $L\geq0$ such that
\[
\left.
x^1 \right|_{[-L,L]}
=\left.x^2 \right|_{[-L,L]},~
\left.
y^1 \right|_{[-L,L]}
=\left.y^2\right|_{[-L,L]}
\quad\Longrightarrow\quad
\rho(e_2(x^1,y^1),e_2(x^2,y^2))<\eps.
\]
Put $M_n=\lceil An\rceil$. Since every point of $Z$ has zero
negative coordinates, for $x^1,y^1,x^2,y^2 \in Z$ we have
\begin{align*}
	&\left.
	x^1 \right|_{[0,M_n+L)}
	=\left.x^2 \right|_{[0,M_n+L)},~
	\left.
	y^1 \right|_{[0,M_n+L)}
	=\left.y^2\right|_{[0,M_n+L)}\\
	&\quad\Longrightarrow\
	\left.T^t x^1\right|_{[-L,L]}
	=\left.T^t x^2\right|_{[-L,L]},~
	\left.T^t y^1\right|_{[-L,L]}
	=\left.T^t y^2\right|_{[-L,L]}
	\quad(0\leq t<M_n)\\  
	&\quad\Longrightarrow\
	\max_{0\leq t<M_n}
	\rho\bigl(T_{\push}^t e_2(x^1,y^1),
	T_{\push}^t e_2(x^2,y^2)\bigr)<\eps\\
	&\quad\Longrightarrow\
	e_2(x^2,y^2)\in
	\widehat B_n^{\ba}(e_2(x^1,y^1),\eps).
\end{align*}

For $E_2(K_i)$, $i\in\{0,1\}$, the number of these sets above is at most
\[
4^{|S_i\cap[0,M_n +L)|}. 
\]
Indeed, for $i\in\{0,1\}$, put
$
F_{i,n}=S_i\cap[0,M_n +L).
$
At each coordinate $t\in F_{i,n}$, the ordered pair
$(x_t,y_t)$ has four possible values in $\{0,1\}^2$.
For each $\omega\in(\{0,1\}^2)^{F_{i,n}}$, extend
$\omega$ by $(0,0)$ outside $F_{i,n}$ to obtain a pair
$(x^\omega,y^\omega)\in K_i^2$.
Every pair in $K_i^2$ agrees with one of these representations
on $[0,M_n +L)$. Hence
\[
E_2(K_i)\subset
\bigcup_{\omega\in(\{0,1\}^2)^{F_{i,n}}}
\widehat B_n^{\ba}\bigl(e_2(x^\omega,y^\omega),\eps\bigr).
\]
Thus $E_2(K_i)$ can be covered by at most
$
4^{|F_{i,n}|}
=4^{|S_i\cap[0,M_n +L)|}
$
induced weighted $n$-Bowen balls of radius $\eps$.
For each $i\in\{0,1\}$, choose endpoints $N_r$ such that
$[N_{r-1},N_r)\cap\Z\subset S_{1-i}$, and put
\[
n_r=\left\lfloor\frac{N_r-L-1}{A}\right\rfloor.
\]
For all sufficiently large such $r$,
\[
M_{n_r}+L\leq N_r,\quad
|F_{i,n_r}|\leq N_{r-1},
\quad
n_r\longrightarrow\infty,\quad
\frac{N_{r-1}}{n_r}\longrightarrow0.
\]
Thus, for every $N\geq1$ and $s>0$, whenever $n_r\geq N$,
\begin{align*}
	\mathscr C_{N,\eps}^{\ba,s}(T_{\push},E_2(K_i))
	\leq
	4^{|F_{i,n_r}|}e^{-sn_r}
	\leq
	\exp\bigl(2N_{r-1}\log2-sn_r\bigr)
	\longrightarrow0.
\end{align*}
Since $\eps>0$ was arbitrary,
\[
\hFH^{\ba}(T_{\push},E_2(K_i))=0,
\qquad i=0,1.
\]

For $C_{01}$, the possible ordered coordinate pairs satisfy
\[
(x_t,y_t)\in
\begin{cases}
	\{(0,0),(1,0)\},&t\in S_0,\\
	\{(0,0),(0,1)\},&t\in S_1.
\end{cases}
\]
Hence the same construction above covers $C_{01}$ by at most
$2^{M_n +L}$ induced weighted $n$-Bowen balls
of radius $\eps$. For every $N\geq1$, $s>A\log2$, and $n\geq N$,
\begin{align*}
	\mathscr C_{N,\eps}^{\ba,s}(T_{\push},C_{01})
	\leq 2^{M_n +L}e^{-sn}
	\leq 2^{L+1}e^{-(s-A\log2)n}
	\longrightarrow0.
\end{align*}
Consequently,
$
\hFH^{\ba}(T_{\push},C_{01})\leq A\log2.
$

For the reverse inequality, take $m=1$ in
\eqref{eq:finite-atomic-subset-encoding}. Recall that
$\Omega_1=\{0,1\}^{\Z_{+}}$. Then we have
\[
\Phi_1(u)=\frac12\bigl(\delta_{p_0(u)}+\delta_{p_1(u)}\bigr),
\qquad
q(T_{\push}^t\Phi_1(u))=\frac12u_t
\quad(t\geq0).
\]
For $(x,y)\in K_0\times K_1$, the sequence
$u_t=x_t+y_t\in\{0,1\}$ satisfies
$p_0(u)=x$ and $p_1(u)=y$. Therefore
$
\Phi_1(\Omega_1)=C_{01}.
$
Let $\lambda_1$ be the fair Bernoulli measure on $\Omega_1$ and set
$
\eta_1=(\Phi_1)_{\push}\lambda_1$. Then
$\eta_1(C_{01})=1.
$
Choose $0<\eps_1<1/4$. Suppose that
\[
\Phi_1(u),\Phi_1(v)\in
\widehat B_n^{\ba}(\gamma,\eps_1),
\qquad \gamma\in\Mcal(X).
\]
Using $|q(\eta)-q(\xi)|\leq\rho(\eta,\xi)$, for every
$0\leq t<M_n$ we obtain
\begin{align*}
	\frac12|u_t-v_t|
	&=\bigl|q(T_{\push}^t\Phi_1(u))
	-q(T_{\push}^t\Phi_1(v))\bigr|\\
	&\leq
	\rho(T_{\push}^t\Phi_1(u),T_{\push}^t\gamma)
	+\rho(T_{\push}^t\gamma,T_{\push}^t\Phi_1(v))
	<2\eps_1<\frac12.
\end{align*}
Since $u_t,v_t\in\{0,1\}$, this implies
$
u_t=v_t,
$ for every $0\leq t<M_n.$
Hence
\[
\eta_1\bigl(\widehat B_n^{\ba}(\gamma,\eps_1)\bigr)
\leq2^{-M_n}
\leq e^{-A(\log2)n},
\qquad\gamma \in\Mcal(X).
\]
Let $0\leq s<A\log2$. For every cover
$
C_{01}\subset
\bigcup_\ell\widehat B_{n_\ell}^{\ba}(\gamma_\ell,\eps_1),
\ n_\ell\geq N,
$
we have
\begin{align*}
	\sum_\ell e^{-sn_\ell}
	\geq
	e^{(A\log2-s)N}
	\sum_\ell
	\eta_1\bigl(\widehat B_{n_\ell}^{\ba}(\gamma_\ell,\eps_1)\bigr)
	\geq e^{(A\log2-s)N}.
\end{align*}
Taking the infimum over these covers gives
\[
\mathscr C_{N,\eps_1}^{\ba,s}(T_{\push},C_{01})
\geq e^{(A\log2-s)N}
\longrightarrow+\infty,
\qquad N\to\infty.
\]
Thus
\[
\hFH^{\ba}(T_{\push},C_{01})
\geq
\hFH^{\ba}(T_{\push},C_{01},\eps_1)
\geq A\log2,
\]
and therefore
$
\hFH^{\ba}(T_{\push},C_{01})=A\log2.
$

Finally,
$E_2(Z)=E_2(K_0)\cup E_2(K_1)\cup C_{01}$ gives
\[
\hFH^{\ba}(T_{\push},E_2(Z))
=\max\{0,0,A\log2\}=A\log2,
\]
which completes the proof.
\end{proof}

\begin{remark}
	\label{rem:subset-scope}
	Consider the two-level identity tower of Proposition
	\ref{prop:weighted-subset-counterexample}, with $A=a_1+a_2$.
	Use the same metric at both levels. 
	For each admissible cover member $V$ meeting $Z$, the set $V$ itself covers $Z\cap V$
	at the prescribed diameter. Hence
	\[
	Q_n(Z,\eps)=N_{1,n}(Z,\eps),\qquad
	\htop^{\ba}(T,Z)=A\htop^{\mathrm{UC}}(T,Z).
	\]
	When $n=N_r$, all coordinates in $[N_{r-1},N_r)$ are free in one
	of $K_0,K_1$. 
	Setting the remaining coordinates equal to zero gives
	$2^{N_r-N_{r-1}}$ points of $Z$ at pairwise $d_{1,N_r}$-distance
	at least one. 
	Since $N_{r-1}/N_r\to0$, the upper capacity entropy of $Z$ is at least $\log 2$. $Z$ is included in a full binary shift, which gives the reverse inequality. 
	By Theorem
	\ref{thm:covering-subset-laws}, Proposition \ref{prop:weighted-subset-counterexample} and Corollary \ref{cor:noninvariant-empirical}
	the two weighted entropies therefore have the following values
	\[
	\begin{array}{c|ccc}
		& Z & E_2(Z) & \Mcal(Z)\\ \hline
		\text{Covering weighted entropy}    & A\log 2 & 2A\log 2 & +\infty\\
		\text{Feng--Huang weighted entropy} & 0       & A\log 2  & +\infty .
	\end{array}
	\]
\end{remark}

The second row of the above table also shows that $E_2(Z)$ can have finite positive Feng--Huang weighted entropy. 
As the following proposition shows, such a value cannot occur on $\Mcal(Z)$ for any nonempty compact $Z$, whether or
not $Z$ is invariant.

\begin{proposition}
	\label{prop:compact-convex-Bowen-dichotomy}
	Let $T:X\to X$ be a continuous map of a compact metrizable space.
	For every nonempty compact convex set $C\subset\Mcal(X)$,
	\[
	\hB(T_{\push},C)\in\{0,+\infty\}.
	\]
	Consequently, for every finite factor tower in this
	subsection, every weight vector $\ba$ satisfying
	\eqref{eq:intro-weights}, and every nonempty compact $Z\subset X_1$,
	\[
	\hFH^{\ba}(T_{1\push},\Mcal(Z))\in\{0,+\infty\}.
	\]
\end{proposition}

\begin{proof}
    Choose a dense sequence $\{f_\ell\}_{\ell\ge1}$
	in the unit ball of $C(X,\mathbb R)$. For a finite signed Borel measure $\sigma$ on $X$, put
	\[
	p(\sigma)=\sum_{\ell=1}^{\infty}2^{-\ell}
	\left|\int_X f_\ell\,d\sigma\right|,
	\qquad
	p_n(\sigma)=\max_{0\le j<n}p(T_{\push}^j\sigma).
	\]
	Then $\rho(u,v)=p(u-v)$ metrizes the weak$^*$ topology on $\Mcal(X)$,
	which Bowen metric is exact $\rho_n(u,v)=p_n(u-v)$. In particular,
	$\rho_n(u,v)\le2$ for all $u,v\in\Mcal(X)$ and $n\ge1$.
	Write $B_n(z,r)$ for the open $\rho_n$-ball in $\Mcal(X)$.
	
	Suppose that $0<H:=\hB(T_{\push},C)<\infty$ and choose $H/2<s<H$.
	By \cite[Proposition~3.2 and Lemma~3.4]{FengHuang2012}, there exist
	$0<\eps\le1$, $N\in\N$, $M>0$, and $\nu\in\Mcal(\Mcal(X))$ such that $\nu(C)=1$ and
	\[
	\nu(B_n(z,\eps))\le M e^{-sn}
	\quad\text{for all } z\in\Mcal(X)\ \text{and } n\ge N.
	\]
	Put $b=\eps/16$, $r=b\eps/4$, and define
	\[
	\Phi(u,v)=(1-b)u+bv,\qquad
	\lambda=\Phi_{\push}(\nu\otimes\nu).
	\]
	Since $\nu(C)=1$ and $C$ is convex, $\lambda(C)=1$. For the analogous estimate for separated sets of fixed orbit length,
	see \cite[proof of Lemma~3.1]{Lacerda2025}.
	
	Fix $z\in\Mcal(X)$ and $n\ge N$. For $u\in C$, let
	\[
	F_u=\{v\in C:\Phi(u,v)\in B_n(z,r)\}.
	\]
	If $v\in F_u$, then
	\begin{align*}
	\rho_n(u,z)
	&\le
	\rho_n(u,\Phi_n(u,v))+\rho_n(\Phi_n(u,v),z)\\
	&\le b\rho_n(u,v)+\rho_n(\Phi(u,v),z)
	<2b+r<\eps .
	\end{align*}
	Thus $F_u$ is empty unless $u\in B_n(z,\eps)$. If $F_u$ is
	nonempty, choose $v_0\in F_u$. For every $v\in F_u$,
	\[
	b\rho_n(v,v_0)
	=\rho_n(\Phi(u,v),\Phi(u,v_0))<2r.
	\]
	Hence $F_u\subset B_n(v_0,\eps)$ and each nonempty $F_u$ satisfies $\nu(F_u)\le Me^{-sn}$.
	Then, we obtain
	\begin{align*}
	\lambda(B_n(z,r))
	&=\int_C \nu(F_u)\, d\nu(u)
	=\int_{C\cap B_n(z,\eps)}\nu(F_u)\,d\nu(u)\\
	&\le M e^{-sn}\nu(B_n(z,\eps))
	\le M^2 e^{-2sn}.
	\end{align*}
	
	For every countable cover $C\subset\bigcup_i B_{n_i}(z_i,r)$
	with $n_i\ge N$, it follows that
	\[
	1=\lambda(C)\le\sum_i\lambda(B_{n_i}(z_i,r))
	\le M^2\sum_i e^{-2s n_i}.
	\]
	Thus 
	$\htop^B(T_{\push},C)\ge2s$, contrary to the choice of $s$.
	
	Finally, if $Z\subset X_1$ is nonempty and compact, then
	$\Mcal(Z)=\{\eta\in\Mcal(X_1):\eta(Z)=1\}$ is nonempty, weak$^*$
	compact and convex. Applying Lemma \ref{lem:FH-Bowen-comparison} on the
	induced tower gives
	\[
	a_1\hB(T_{1\push},\Mcal(Z))
	\le \hFH^{\ba}(T_{1\push},\Mcal(Z))
	\le A\hB(T_{1\push},\Mcal(Z)).
	\]
	Since $a_1>0$ and $A=\sum_{i=1}^k a_i<\infty$, $\htop^B(T_{1 \push},\Mcal(Z))$ and
	$\htop^{\ba}(T_{1\push},\Mcal(Z))$ are either both
	zero or both infinite.
\end{proof}

\section*{Use of generative AI}

The author formulated the research questions, set the mathematical
direction of the work, and guided the preparation and revision of the
manuscript. 
Under the author's guidance, OpenAI's ChatGPT ([ChatGPT-6],
available at \url{https://chatgpt.com}) was used to help explore proof strategies, locate relevant literature, and revise portions of the text.
In particular, the tool suggested
combining convex combinations with a dynamical Frostman estimate
in the proof of Proposition \ref{prop:compact-convex-Bowen-dichotomy} to show
that the Bowen entropy of every nonempty compact convex set of
probability measures is either zero or infinite. 
The author determined
which arguments and revisions to incorporate and takes full
responsibility for the mathematical results, proofs, references, and final text.

\end{document}